\pdfoutput=1
\documentclass[11pt,reqno]{amsart}

\usepackage[utf8]{inputenc}
\usepackage[T1]{fontenc}
\usepackage[a4paper]{geometry}

\RequirePackage{amsmath,amsfonts,amssymb,bbm,mathtools,amsthm,mathrsfs,bm,booktabs}
\usepackage{mleftright}
\mleftright
\RequirePackage[inline]{enumitem}
\RequirePackage[authoryear]{natbib}
\RequirePackage[colorlinks=true,linkcolor=blue,citecolor=blue,urlcolor=blue,pdfborder={0 0 0}]{hyperref}

\newcommand{\bibdoi}[1]{\url{https://doi.org/#1}}

\numberwithin{equation}{section}
\theoremstyle{plain}
\newtheorem{theorem}{Theorem}[section]
\newtheorem{proposition}[theorem]{Proposition}
\newtheorem{corollary}[theorem]{Corollary}
\newtheorem{lemma}[theorem]{Lemma}

\newcommand{\RR}{\mathbb R}
\newcommand{\ER}{\overline{\mathbb R}}
\newcommand{\EE}{\mathbb E}
\newcommand{\PP}{\mathbb P}
\newcommand{\1}{\mathbbm 1}
\newcommand{\Fbar}{\bar F}
\newcommand{\GL}{\mathrm{GL}}
\newcommand{\BL}{\mathrm{BL}}
\DeclareMathOperator{\Var}{Var}
\DeclareMathOperator{\Cov}{Cov}
\newcommand{\nLone}[1]{\lVert #1\rVert_{1}}
\newcommand{\nA}[1]{\lVert #1\rVert_{A}}
\newcommand{\nsup}[1]{\lVert #1\rVert_{\infty}}
\newcommand{\conddef}[1]{\hypertarget{cond:#1}{\textup{(#1)}}}
\DeclareRobustCommand{\cond}[1]{\hyperlink{cond:#1}{\textup{(#1)}}}

\allowdisplaybreaks[4]

\begin{document}

\title[The integrated quantile process under heavy tails]{The integrated quantile process under heavy tails}

\author{Brendan K.\ Beare}
\address{School of Economics,
	University of Sydney, City Road.
	Darlington, NSW 2006, Australia.}
\email{brendan.beare@sydney.edu.au}

\author{Tetsuya Kaji}
\address{Booth School of Business,
	University of Chicago, 5807 S.\ Woodlawn Ave.
	Chicago, IL 60637, USA.}
\email{tkaji@chicagobooth.edu}

\date{\today}

\begin{abstract}
We establish necessary and sufficient conditions for weak convergence of the integrated quantile process at the root-$n$ rate under iid sampling. The conditions depend on whether errors are measured in the Alexiewicz, $L^1$, or uniform norm. Under the two integral norms, a finite left second moment is necessary, while distinct right-tail conditions allow an infinite mean. With a finite absolute mean, both criteria reduce to the left second moment condition. Under the uniform norm, weak convergence occurs exactly when the variance is finite and the quantile function is continuous. For each norm the conditions also characterize tightness, the limit is Gaussian, and the ordinary empirical bootstrap is consistent. For nonnegative distributions with finite positive mean, we further establish necessary and sufficient conditions for weak convergence of the Lorenz process at the root-$n$ rate: under the two integral norms the condition is finite variance, while under the uniform norm a continuous quantile function is also required. Under infinite variance, an assumed slower-rate distributional limit for the sample mean determines the Lorenz process limit under both integral norms and a corresponding Gini limit. We also establish efficiency of the empirical estimators under bounded likelihood tilts.
\end{abstract}

\maketitle

\section{Introduction}\label{sec:intro}
Let $X$ be a random variable with distribution function $F$ and quantile function $Q$, and let $Q_n$ be the empirical counterpart to $Q$ based on independent and identically distributed (iid) observations $X_1,\dots,X_n$ with distribution function $F$. Assuming that the negative part of $X$ is integrable, we study the integrated quantile process
\[
W_n(u) = \sqrt{n}\{\GL_n(u) - \GL(u)\}, \qquad \GL_n(u) = \int_0^u Q_n(v)\,\mathrm{d}v, \qquad \GL(u) = \int_0^u Q(v)\,\mathrm{d}v,
\]
where $u\in[0,1)$. The curve $\GL$ measures cumulative contributions from the lower part of the distribution; for nonnegative observations it is the generalized Lorenz curve. Our aim is to characterize exactly when the integrated quantile process has a distributional limit, and to establish bootstrap consistency under those conditions. The answer depends on how errors near the upper endpoint are measured. We initially exclude the endpoint $u = 1$, since the positive part of $X$ need not be integrable.

Classical functional limit theory for integrated quantiles and Lorenz curves was developed by \citet{Goldie77} and \citet[Sections~10--11]{CsorgoCsorgoHorvath86}. Related normal and stable approximations for integrals of the empirical distribution function appear in \citet{CsorgoCsorgoHorvathMason86b}. More recently, \citet{Carcamo17} has studied iterated integrals of the empirical distribution process, giving exact conditions for weak convergence under $L^p$ norms and sufficient conditions under the uniform norm. We obtain exact conditions for the integrated quantile process under three norms, including cases with infinite right mean, and identify how the nonlinear inversion affects both convergence and its bootstrap approximation.

Besides the uniform norm, we consider the integral norms
\[
\nLone{f} = \int_0^1 |f(v)|\,\mathrm{d}v, \qquad \nA{f} = \sup_{0 \le u \le 1}\left|\int_0^u f(v)\,\mathrm{d}v\right|.
\]
The first is the usual $L^1$ norm and measures total absolute error; the second is called the Alexiewicz norm \citep{Alexiewicz48} and measures the largest accumulated signed error. Both are weaker than the uniform norm, and $\nA{f} \le \nLone{f}$. For the Alexiewicz norm we use the completed space $A(0,1)$, identified with continuous primitives vanishing at zero; its elements need not be ordinary functions. The formal construction, following \citet[Section~4]{Talvila08}, is given in Section~\ref{sec:setting}. Integration can suppress large errors concentrated near the upper endpoint, so convergence in these spaces can hold even when the endpoint itself has no Gaussian limit at the root-$n$ rate.

Our forthcoming article \citep{BeareKaji25} gives a necessary and sufficient condition for the \emph{unintegrated} quantile process $\sqrt{n}(Q_n - Q)$ to converge weakly under the $L^1$ norm. That condition, called Property Q there, is
\[
	Q \text{ is locally absolutely continuous}, \qquad \int_0^1 \sqrt{u(1-u)}\,\mathrm{d}Q(u) < \infty.
\]
The tail integrability condition is strictly stronger than $\EE X^2 < \infty$. By continuity of the integration map from the $L^1$ norm to the uniform norm, Property Q is sufficient for $W_n$ to converge weakly under the uniform norm. See also \citet[Chapter~1]{Kaji18}.

For each of the three norms, the exact convergence conditions obtained here are strictly weaker than Property Q. Even under the uniform norm, finite second moment replaces the stronger tail integral, and continuity of $Q$ replaces local absolute continuity. For either integral norm, no continuity of $Q$ is required and the right tail can have infinite mean. Thus the present results cover laws for which the $L^1$ quantile process limit in \citet{BeareKaji25} does not exist. They cannot be obtained merely by integrating that limit theorem. We analyze the integrated process directly, using an exact remainder identity for the integral norms and differentiability in primitive norms for the uniform case. The necessity arguments then identify precisely which tail and support restrictions are required under each norm.

\emph{Exact convergence conditions.} Write $\Fbar = 1 - F$, $x_- = \max(-x, 0)$, and $K(x) = \smallint_0^x \Fbar(t)\,\mathrm{d}t$, with the usual signed integral when $x < 0$. Table~\ref{tab:main} gives the exact conditions for weak convergence of $W_n$ under each norm. For the integral norms, the natural domain is $\EE X_- < \infty$ and $\smallint_0^\infty \Fbar(x)^2\,\mathrm{d}x < \infty$, denoted by \cond{W} below; it ensures that $W_n$ is an $L^1$ random element. The uniform formulation assumes $\EE|X| < \infty$, so that the process extends continuously to $u = 1$. Within these domains, the conditions also characterize tightness, and the limits are centered Gaussian.

\begin{table}
\centering
\caption{Exact conditions for weak convergence of $W_n$. The integral norm rows assume \cond{W}; the uniform norm row assumes $\EE|X| < \infty$.}\label{tab:main}
\begin{tabular}{ll}
\toprule
Norm & Necessary and sufficient condition \\
\midrule
Alexiewicz & $\EE\{K(X)^2\} < \infty$ \\
$L^1$ & $\EE X_-^2 < \infty$ and $\smallint_0^\infty \Fbar(x)^{3/2}\,\mathrm{d}x < \infty$ \\
Uniform & $\EE X^2 < \infty$ and $Q$ continuous on $(0,1)$ \\
\bottomrule
\end{tabular}
\end{table}

The asymmetry between the two tails is substantial. A finite left second moment is necessary under all three norms. With a finite absolute mean, it is also sufficient under both integral norms. In particular, every nonnegative finite-mean law satisfies both integral criteria, even if its variance is infinite. When the right mean is infinite, the Alexiewicz condition is strictly weaker than the $L^1$ condition; the logarithmic tail family discussed in Section~\ref{subsec:tails} separates them. The finite-mean coincidence of their criteria therefore does not extend to the full domain. The uniform norm imposes both a stronger right-tail requirement and a support restriction. Continuity of $Q$ excludes gaps in the support, but does not exclude atoms.

The ordinary empirical bootstrap reproduces each Gaussian limit under the same conditions. This contrasts with the bootstrap inconsistency for the sample mean established by \citet{Athreya87} under stable tail assumptions with index between one and two: for nonnegative observations in that regime, $W_n$ has a Gaussian limit and a consistent bootstrap under either integral norm.

\emph{Proof strategy.} For the integral norms, we decompose the process into a normalized sum of centered iid random functions and a nonnegative remainder. Nonnegativity makes the remainder's $L^1$ and Alexiewicz norms equal, and an exact identity relates their common value to the integrated squared error of the empirical cdf. When the right mean is infinite, this error has infinite expectation, so we use tail truncation to establish negligibility of the remainder. Sufficiency then reduces to convergence of the linear term. For the Alexiewicz norm, an empirical process representation of its primitive allows us to work with the transformed observations $K(X_i)$, whose second moment can be finite even when $X$ has infinite mean. For the $L^1$ norm, we rescale the summands to apply a central limit theorem in $L^2(0,1)$, then transfer the limit back to $L^1(0,1)$.

To prove necessity, we first consider the signed area under $W_n$. Integrating the decomposition expresses this area as a centered, normalized sum of $K(X_i)$ plus a nonnegative remainder. The remainder can offset negative fluctuations of the sum, so we compare the areas from two independent samples to show that tightness forces $\EE\{K(X)^2\}<\infty$. Together with sufficiency, this makes tightness of the area equivalent to tightness of the entire process under the Alexiewicz norm. For $L^1$ tightness, we also examine integrals over disjoint intervals approaching $u=1$. For an $L^1$ limit, the absolute values of these integrals must be summable. Lower bounds on their Gaussian fluctuations then force the stronger right-tail condition $\smallint_0^\infty\Fbar^{3/2}<\infty$.

For the uniform norm, we use the convex conjugacy of integrated distribution and quantile functions \citep{GushchinBorzykh17,OgryczakRuszczynski02}. Perturbing the integrated cdf perturbs a convex maximization problem; continuity of $Q$ supplies the uniqueness of the maximizer for each $0<u<1$ needed to identify the derivative. Measuring perturbations through their primitives gives uniform Hadamard differentiability without a density or local absolute continuity assumption on $Q$. This yields sufficiency from an empirical-primitive central limit theorem under a finite second moment. Necessity has two sources. The endpoint $W_n(1) = \sqrt{n}(\overline{X}_n - \EE X)$ forces the second moment to be finite, while a gap in the support produces fluctuations of nonvanishing size on intervals whose lengths tend to zero. Such fluctuations contradict tightness in the space of continuous functions. These arguments account separately for the two uniform conditions in Table~\ref{tab:main}.

\emph{Normalized Lorenz curves.} For nonnegative laws with $0 < \mu = \EE X < \infty$, we also consider the normalized Lorenz curve $L = \GL/\mu$ and its empirical version $L_n = \GL_n/\overline{X}_n$ on samples with positive mean. Estimating the denominator transmits sample mean fluctuations across the curve. Consequently, finite second moment becomes necessary and sufficient for root-$n$ convergence under both integral norms; weak convergence under the uniform norm additionally requires continuity of $Q$.

Infinite variance gives a complementary regime. This regime is empirically relevant: fitted Pareto coefficients for top incomes in the United States imply a right tail index below two in recent decades (\citealp[p.~15]{AtkinsonPikettySaez11}; \citealp[p.~33]{Jones15}), so that the variance is infinite if the fitted tail is taken literally. If $r_n(\overline{X}_n - \mu)$ converges in distribution to a random variable $S$ for some sequence $r_n \to \infty$ with $r_n/\sqrt{n} \to 0$, then
\[
	r_n(L_n - L) \rightsquigarrow -\frac{S}{\mu}L \quad \text{in both } L^1(0,1) \text{ and } A(0,1).
\]
In this case the contribution of the integrated quantile process is asymptotically negligible, and sample mean fluctuations determine the limit. If $\mathbb P(S\ne0)>0$, tightness under the uniform norm is impossible: $r_n(L_n-L)$ vanishes at $u=1$, whereas $-(S/\mu)L(1)=-S/\mu$ is nonzero with positive probability. Integrating the curve gives the corresponding Gini limit, complementing the $L$-statistic treatment of \citet{ZitikisGastwirth02} and the stable Gini results of \citet{FontanariTalebCirillo18}.

\emph{Efficiency.} We also establish regularity and efficiency of the empirical estimators relative to bounded likelihood tilts. For the integrated quantile curve, these conclusions hold under the exact convergence conditions for each norm, including cases with infinite right mean under the integral norms. Under $\mathbb E\{K(X)^2\}<\infty$, the $L^1$ convergence condition is also necessary for the existence of any regular $L^1$ estimator of the integrated quantile curve. For nonnegative laws with finite positive mean, the empirical Lorenz curve and Gini coefficient are efficient under their respective Gaussian convergence conditions. If the variance is infinite, no regular root-$n$ estimator of either quantity exists.

The remainder of the paper is organized as follows. Section~\ref{sec:setting} develops the common decomposition and empirical process tools. Sections~\ref{sec:integral} and~\ref{sec:uniform} give the exact convergence criteria, and Section~\ref{sec:bootstrap} establishes bootstrap consistency. Section~\ref{sec:lorenz} treats Lorenz curves and the Gini coefficient; Section~\ref{sec:efficiency} gives the efficiency results. A Lean formalization of the results in this paper is available at \url{https://github.com/kajitetsuya/lean-quantile-process}.%

\section{Setting and an exact decomposition}\label{sec:setting}
Let $X, X_1, X_2, \dots$ be iid real random variables with distribution function $F$, and write $\Fbar = 1 - F$, $x_+ = \max(x, 0)$ and $x_- = \max(-x, 0)$. Let $F_n$ be the empirical distribution function of $X_1, \dots, X_n$, and put $\mathbb F_n = \sqrt{n}(F_n - F)$. Write $P$ and $P_n$ for the corresponding probability measures. For a distribution function $G$, write $Q_G(u) = \inf\{x : G(x) \ge u\}$, $0 < u < 1$, and $\GL_G(u) = \smallint_0^u Q_G(v)\,\mathrm{d}v$ whenever the integral is finite. We abbreviate $Q_F$, $Q_{F_n}$, $\GL_F$ and $\GL_{F_n}$ to $Q$, $Q_n$, $\GL$ and $\GL_n$. The process of interest is
\begin{equation}\label{eq:Wn}
W_n(u) = \sqrt{n}\{\GL_n(u) - \GL(u)\}, \qquad 0 \le u < 1.
\end{equation}
It is finite on this interval when $\EE X_- < \infty$; its value at $1$ is defined when $\EE|X| < \infty$. We also set $\alpha_F = \inf\{x : F(x) > 0\}$ and $\beta_F = \sup\{x : F(x) < 1\}$, and extend $Q$ by $Q(0) = \alpha_F$ and $Q(1) = \beta_F$.

\subsection{Spaces and the domain condition}\label{subsec:spaces}
The norm introduced by \citet{Alexiewicz48} measures a function through the supremum norm of its primitive. We use the completed space, whose elements may be distributions rather than ordinary functions. Write $C_0([0,1]) = \{U \in C([0,1]) : U(0) = 0\}$, with the uniform norm. The Alexiewicz space on $(0,1)$ is
\[
A(0,1) = \{U' : U \in C_0([0,1])\}, \qquad \nA{U'} = \nsup{U},
\]
where $U'$ denotes the distributional derivative of $U$, namely the continuous linear functional on $C_c^\infty(0,1)$ defined by
\[
U'(\varphi) := -\int_0^1 U(u)\varphi'(u)\,\mathrm{d}u, \qquad \varphi \in C_c^\infty(0,1).
\]
Here $C_c^\infty(0,1)$ is the space of infinitely differentiable functions with compact support in $(0,1)$, equipped with its usual test function topology.

The primitive map $J_0:A(0,1)\to C_0([0,1])$, defined by $J_0(U') = U$, is an isometric isomorphism. For $f \in L^1(0,1)$ it gives $(J_0 f)(t) = \smallint_0^t f(u)\,\mathrm{d}u$, so $L^1(0,1)$ embeds continuously in $A(0,1)$ and
\[
\nA{f} \le \nLone{f} \le \nsup{f} \quad \text{for } f \in C_0([0,1]).
\]
In fact, $A(0,1)$ is the completion of $L^1(0,1)$ in the Alexiewicz norm: piecewise linear primitives vanishing at zero are uniformly dense in $C_0([0,1])$. An element of $A(0,1)$ need not be an ordinary function; we interpret $\smallint_0^t f$ as $(J_0 f)(t)$ throughout. Put $U_n = J_0 W_n$ whenever $W_n \in L^1(0,1)$.

We also use the analogous space on the real line. With $\ER = [-\infty, \infty]$ denoting the compactified line, let
\[
C_e = \{v \in C(\ER) : v(-\infty) = 0\}, \qquad A = \{v' : v \in C_e\}, \qquad \nA{v'} = \nsup{v}.
\]
The primitive map $J:A\to C_e$, defined by $J(v') = v$, is again an isometric isomorphism; for a locally integrable $g \in A$, $(Jg)(x) = \smallint_{-\infty}^x g(t)\,\mathrm{d}t$ as an improper integral. This continuous-primitive formulation is developed by \citet[Section~4 and Theorem~25]{Talvila08}. Both Alexiewicz spaces are separable Banach spaces. Weak convergence in either is equivalent to weak convergence of the corresponding primitives under the uniform norm.

The natural domain condition for the integral norms is
\[
\EE X_- < \infty, \qquad \int_0^\infty \Fbar(x)^2\,\mathrm{d}x < \infty. \tag*{\conddef{W}}
\]
It is implied by $\EE|X| < \infty$, but permits an infinite right mean.

\begin{lemma}[Domain]\label{lem:domain}
If $\EE X_- = \infty$, then $\smallint_0^u Q(v)_-\,\mathrm{d}v = \infty$ for every $0 < u \le 1$. If $\EE X_- < \infty$, then $\GL(u)$ is finite for $0 \le u < 1$, and
\begin{equation}\label{eq:domain-identity}
\int_0^1 (1 - v)|Q(v)|\,\mathrm{d}v = \int_{-\infty}^0 \left(F(x) - \frac{F(x)^2}{2}\right)\mathrm{d}x + \frac{1}{2}\int_0^\infty \Fbar(x)^2\,\mathrm{d}x.
\end{equation}
Consequently $W_n \in L^1(0,1)$ for every $n$ if and only if \cond{W} holds. Under this condition, $W_n$ is a Borel random element of $L^1(0,1)$ and $A(0,1)$, and $U_n$ is a Borel random element of $C_0([0,1])$.
\end{lemma}

\begin{proof}
Since $\smallint_0^1 Q(v)_-\,\mathrm{d}v = \EE X_-$ and
$Q_-$ is bounded on $[u,1)$ for every $0<u<1$, the first
assertion is immediate. If $\EE X_-<\infty$, then $Q_-$ is
integrable and $Q_+$ is bounded on $(0,u]$ for each $0<u<1$,
so $\GL(u)$ is finite.

To establish \eqref{eq:domain-identity}, the equivalence
$Q(v)\le x$ if and only if $v\le F(x)$ gives the layer-cake identities
\[
Q(v)_+ = \int_0^\infty \1\{F(x) < v\}\,\mathrm{d}x, \qquad Q(v)_- = \int_{-\infty}^0 \1\{v \le F(x)\}\,\mathrm{d}x.
\]
Tonelli's theorem now yields \eqref{eq:domain-identity}. If $\EE X_- < \infty$, the bounds
\[
\int_0^u Q(v)_+\,\mathrm{d}v - \EE X_- \le \GL(u), \qquad |\GL(u)| \le \int_0^u |Q(v)|\,\mathrm{d}v
\]
and Tonelli's theorem show that $\GL \in L^1$ exactly under \cond{W}. The same is true of $W_n$, since $\GL_n$ is bounded. Finally, $\GL_n$ is a continuous function of the order statistics with values in $C_0([0,1])$. The continuous inclusion of $C_0([0,1])$ into $L^1(0,1)$
and the fact that $\GL\in L^1(0,1)$ show that
$W_n=\sqrt n(\GL_n-\GL)$ is Borel measurable in $L^1(0,1)$.
The continuous inclusion of $L^1(0,1)$ into $A(0,1)$ and the continuity of the primitive map
$J_0:A(0,1)\to C_0([0,1])$ then establish the asserted measurability of $W_n$ and $U_n$.
\end{proof}

\subsection{The empirical primitive}\label{subsec:empirical}
For $x, z \in \RR$, define
\[
\chi_x(z) = z \wedge x - x\1\{x < 0\}, \qquad \chi_{-\infty}(z) = 0, \qquad \chi_\infty(z) = z.
\]
For each $z$, the map $x \mapsto \chi_x(z)$ belongs to $C_e$ and is bounded in absolute value by $|z|$. Moreover, $z \mapsto \chi_{\cdot}(z)$ is $1$-Lipschitz from $\RR$ into $C_e$. Thus, if $\EE|X| < \infty$, the identity
\begin{equation}\label{eq:empirical-primitive}
(J\mathbb F_n)(x) = -\frac{1}{\sqrt{n}}\sum_{i=1}^n \{\chi_x(X_i) - \EE\chi_x(X)\}, \qquad x \in \ER,
\end{equation}
defines a Borel random element of $C_e$. For finite $x$, it follows by integrating $F_n - F$ over $(-\infty, x]$ and using $(x - z)_+ = x - z \wedge x$; the endpoint values follow by dominated convergence. In particular, $\mathbb F_n \in A$ and $(J\mathbb F_n)(\infty) = -n^{-1/2}\sum_{i=1}^n (X_i - \EE X)$.

\begin{lemma}[Tight normalized sums]\label{lem:tight-sums}
Let $\xi, \xi_1, \xi_2, \dots$ be iid real random variables, and let $c \in \RR$. If $n^{-1/2}\sum_{i=1}^n (\xi_i - c)$ is tight, then $\EE\xi^2 < \infty$. In particular, this holds with $c = \EE\xi$ when $\EE|\xi| < \infty$.
\end{lemma}

\begin{proof}
Let $\xi'$ be an independent copy of $\xi$, and put $Y = \xi - \xi'$. If $\EE\xi^2 = \infty$, then $\EE Y^2 = \infty$: choose $M$ with $\PP(|\xi'| \le M) > 0$ and use $\EE Y^2 \ge \PP(|\xi'| \le M)\EE(|\xi| - M)_+^2$. Writing $\theta(s) = \EE\cos(sY)$, Fatou's lemma gives, for $t \ne 0$,
\[
\liminf_{n \to \infty} n\{1 - \theta(t/\sqrt{n})\} \ge \EE(t^2 Y^2/2) = \infty.
\]
Since $\theta(t/\sqrt{n}) \to 1$, it follows that $\theta(t/\sqrt{n})^n \to 0$. But the independent-copy differences of the normalized sums, $n^{-1/2}\sum_{i=1}^n Y_i$, are tight whatever the centering $c$, and these are their characteristic functions. A weakly convergent subsequence would therefore have a characteristic function equal to zero off the origin, a contradiction.
\end{proof}

\begin{theorem}[Convergence of the empirical primitive]\label{thm:empirical}
Suppose $\EE|X| < \infty$. Then $J\mathbb F_n$ is tight in $C_e$ if and only if $\EE X^2 < \infty$. In that case $J\mathbb F_n \rightsquigarrow Z$ in $C_e$, equivalently $\mathbb F_n \rightsquigarrow J^{-1}Z$ in $A$, where $Z$ is centered Gaussian with
\[
\Cov\{Z(x), Z(y)\} = \Cov\{\chi_x(X), \chi_y(X)\}, \qquad x, y \in \ER.
\]
Moreover, $Z(\alpha_F) = 0$ almost surely.
\end{theorem}

\begin{proof}
Necessity follows by evaluating \eqref{eq:empirical-primitive} at $\infty$ and applying Lemma~\ref{lem:tight-sums}. For sufficiency, the classes $\{\chi_x : x \le 0\}$ and $\{\chi_x : x \ge 0\}$ are each pointwise ordered, so their subgraphs form two nested families. Each family is therefore a VC-subgraph class, and so is their union, since the union of two VC-subgraph classes is again one. It has square-integrable envelope $|z|$, and rational $x$, together with the endpoints, give a countable pointwise dense subclass. By the VC-subgraph entropy bound of \citet[Theorem~3.11]{vdGeer00}, applied with the empirical measure in place of $Q$, the $L^2(P_n)$ entropy of the class at radius $\delta$ is at most a constant multiple of $1+\log_+(\|z\|_{2,P_n}/\delta)$. Since $\|z\|_{2,P_n}\to(\EE X^2)^{1/2}$ almost surely, the random-entropy condition (6.4) of \citet[Theorem~6.2]{vdGeer00} holds with $H(\delta)=1+\log_+(1/\delta)$, which satisfies the integrability condition (6.3) there. That central limit theorem gives weak convergence in $\ell^\infty(\ER)$ to a tight centered Gaussian limit with the stated covariance. Each process lies in the closed separable subspace $C_e$, so the limit also lies there and convergence holds in $C_e$. Finally, $\chi_{\alpha_F}(X)$ is almost surely constant, which gives $Z(\alpha_F) = 0$.
\end{proof}

Related uniform approximations under a finite second moment were obtained by \citet[Corollary~2.1]{CsorgoCsorgoHorvathMason86b}. For positive $X$, \citet{Carcamo17} studies iterated reverse empirical integrals and gives exact conditions for their convergence in finite $L^p$ norms. For one integration, his Theorem~2 and Remark~6 establish weak convergence under the uniform norm of the reverse primitive $\smallint_t^\infty \mathbb F_n(x)\,\mathrm{d}x$ under $\smallint_0^\infty \Fbar(x)^{1/2}\,\mathrm{d}x < \infty$, and note that a finite second moment is necessary. Theorem~\ref{thm:empirical} supplies this exact moment condition; the reverse primitive is $(J\mathbb F_n)(\infty) - (J\mathbb F_n)(t)$.

\subsection{Exact linearization}\label{subsec:linearization}
The following deterministic identity separates the integrated quantile increment into a linear term and a nonnegative remainder. No continuity assumption on either distribution function is needed.

\begin{lemma}[Exact decomposition]\label{lem:decomposition}
For $u, a, b \in [0,1]$, set
\[
r(u; a, b) = (u - a)_+ - (u - b)_+ + (a - b)\1\{b < u\}.
\]
Then
\begin{equation}\label{eq:r-bounds}
0 \le r(u; a, b) \le |a - b|\1\{|u - b| \le |a - b|\}, \qquad \int_0^1 r(u; a, b)\,\mathrm{d}u = \frac{(a - b)^2}{2}.
\end{equation}
If $F$ and $G$ have finite left first moments, then, for every $0 < u < 1$,
\begin{equation}\label{eq:decomp}
\GL_G(u) - \GL_F(u) = -\int_{\RR} (G - F)(x)\1\{F(x) < u\}\,\mathrm{d}x + \rho(u; G, F),
\end{equation}
where $\rho(u; G, F) = \smallint_{\RR} r(u; G(x), F(x))\,\mathrm{d}x$ is finite and nonnegative. Moreover, as an equality in $[0, \infty]$,
\begin{equation}\label{eq:area}
\int_0^1 \rho(u; G, F)\,\mathrm{d}u = \frac{1}{2}\int_{\RR} (G - F)(x)^2\,\mathrm{d}x.
\end{equation}
\end{lemma}

\begin{proof}
The assertions in \eqref{eq:r-bounds} follow by considering $a \le b$ and $a > b$ and integrating the resulting triangular functions. The layer-cake identities used in the proof of Lemma~\ref{lem:domain} give
\[
\GL_G(u) = \int_0^\infty (u - G(x))_+\,\mathrm{d}x - \int_{-\infty}^0 \{u \wedge G(x)\}\,\mathrm{d}x.
\]
Both terms are finite for $u < 1$. Subtract the corresponding identity for $F$ and use $u \wedge a = u - (u - a)_+$. The first term on the right-hand side of \eqref{eq:decomp} is absolutely integrable, since
\[
\int_{\RR} |G - F|(x)\1\{F(x) < u\}\,\mathrm{d}x \le \int_{-\infty}^0 (F + G)(x)\,\mathrm{d}x + Q(u)_+ < \infty.
\]
The definition of $r$ now gives \eqref{eq:decomp}, including finiteness of $\rho$, and Tonelli's theorem gives \eqref{eq:area}.
\end{proof}

For $G=F_n$, the remainder $\rho(u;F_n,F)$ is the Vervaat process defined by \citet[equation~(5.5)]{DavydovZitikis03}; its uniform-distribution version was studied by \citet[Section~6]{Vervaat72}. This process is also used in Lorenz process approximation by \citet[Section~4]{CsorgoGastwirthZitikis98}; see \citet[Theorem~2]{GribkovaWangZitikis26} for an integrated quantile decomposition with finite left first moments. We use the exact area identity \eqref{eq:area} to control the remainder in the proofs of weak convergence and bootstrap consistency under the two integral norms.

For fixed $F$, the first term on the right-hand side of \eqref{eq:decomp} is linear in the perturbation $G-F$. To express it as an empirical average when $G=F_n$, define, for $x \in \RR$ and $0 < u < 1$,
\[
K(x) = \int_0^x \Fbar(t)\,\mathrm{d}t, \qquad \phi_x(u) = x \wedge Q(u) - 0 \wedge Q(u) = \int_0^x \1\{F(t) < u\}\,\mathrm{d}t.
\]
When $\EE X_- < \infty$, put $m(u) = \EE\phi_X(u)$ and $\psi_x(u) = \phi_x(u) - m(u) = x \wedge Q(u) - \EE\{X \wedge Q(u)\}$.

\begin{lemma}[Linear term]\label{lem:linear}
For $x, y \in \RR$,
\begin{equation}\label{eq:phi-norms}
\begin{gathered}
\int_0^1 \phi_x(u)\,\mathrm{d}u = K(x), \qquad \nA{\phi_x} = \nLone{\phi_x} = |K(x)|, \\
\nA{\phi_x - \phi_y} = \nLone{\phi_x - \phi_y} = |K(x) - K(y)| \le |x - y|.
\end{gathered}
\end{equation}
Under \cond{W}, $\phi_X$ is Bochner integrable in $L^1(0,1)$ with mean $m$, and
\begin{equation}\label{eq:psi-moment}
\EE|K(X)| \le \EE X_- + \int_0^\infty \Fbar(x)^2\,\mathrm{d}x < \infty, \qquad \nLone{\psi_x} \le |K(x)| + \EE|K(X)|.
\end{equation}
In particular,
\begin{equation}\label{eq:psi-area}
\int_0^1 \psi_x(u)\,\mathrm{d}u = K(x) - \EE K(X).
\end{equation}
If $G = \sum_j w_j \1\{x_j \le \cdot\}$ for finitely many $x_j \in \RR$ and real weights $w_j$ with $\sum_j w_j = 1$, then, assuming only $\EE X_- < \infty$,
\begin{equation}\label{eq:finite-support}
-\int_{\RR} (G - F)(t)\1\{F(t) < u\}\,\mathrm{d}t = \sum_j w_j \psi_{x_j}(u), \qquad 0 < u < 1.
\end{equation}
\end{lemma}

\begin{proof}
The functions $\phi_x$ and $\phi_x - \phi_y$ have constant signs. Integrating their indicator representations and using $\smallint_0^1 \1\{F(t) < u\}\,\mathrm{d}u = \Fbar(t)$ gives \eqref{eq:phi-norms}. Tonelli's theorem also gives $\EE K(X_+) = \smallint_0^\infty \Fbar^2$, while $|K(X)| \le X_-$ for $X < 0$. Thus $x \mapsto \phi_x$ is continuous into $L^1$, and under \cond{W} we have $\EE\nLone{\phi_X}<\infty$. Fubini's theorem identifies the Bochner mean of $\phi_X$ with $m$ and proves \eqref{eq:psi-moment}--\eqref{eq:psi-area}. For the last assertion, Fubini on each half-line yields
\begin{equation}\label{eq:m}
m(u) = \int_{\RR} \{\1\{t \ge 0\} - F(t)\}\1\{F(t) < u\}\,\mathrm{d}t.
\end{equation}
Subtracting this from the integral formula for $\phi_{x_j}$, and summing with weights $w_j$, gives \eqref{eq:finite-support}. All these integrals are absolutely convergent when $\EE X_- < \infty$ and $u < 1$.
\end{proof}

\begin{proposition}[Process decomposition]\label{prop:process-decomposition}
Assume \cond{W}, and set
\[
S_n = \frac{1}{\sqrt{n}}\sum_{i=1}^n \psi_{X_i}, \qquad R_n(u) = \sqrt{n}\,\rho(u; F_n, F).
\]
Then $W_n = S_n + R_n$ pointwise on $(0,1)$ and in both $L^1(0,1)$ and $A(0,1)$, with
\begin{equation}\label{eq:Sn}
S_n(u) = -\int_{\RR} \mathbb F_n(x)\1\{F(x) < u\}\,\mathrm{d}x,
\end{equation}
\begin{equation}\label{eq:Rn}
R_n \ge 0, \qquad \nA{R_n} = \nLone{R_n} = \frac{1}{2\sqrt{n}}\int_{\RR} \mathbb F_n(x)^2\,\mathrm{d}x < \infty.
\end{equation}
The summands $\psi_{X_i}$ are Borel random elements of $L^1(0,1)$ with Bochner mean zero. Moreover,
\begin{equation}\label{eq:endpoint}
U_n(1) = \frac{1}{\sqrt{n}}\sum_{i=1}^n \{K(X_i) - \EE K(X)\} + \nLone{R_n},
\end{equation}
and, allowing infinite values,
\begin{equation}\label{eq:ERn}
\EE\nLone{R_n} = \frac{1}{2\sqrt{n}}\int_{\RR} F(x)\Fbar(x)\,\mathrm{d}x \le \frac{\EE|X|}{2\sqrt{n}}.
\end{equation}
\end{proposition}

\begin{proof}
Apply \eqref{eq:finite-support} with $G=F_n$ and weights $1/n$, and multiply by $\sqrt n$ to obtain \eqref{eq:Sn}. Lemma~\ref{lem:decomposition} with $G=F_n$ then gives $W_n=S_n+R_n$. Lemmas~\ref{lem:domain} and~\ref{lem:linear} place $W_n$ and $S_n$ in $L^1$, so their nonnegative difference $R_n$ is integrable. Its two norms equal its integral, which is \eqref{eq:Rn} by \eqref{eq:area}. Integrating $S_n$ and using \eqref{eq:psi-area} gives \eqref{eq:endpoint}. Finally, Tonelli's theorem and $\EE\mathbb F_n(x)^2 = F(x)\Fbar(x)$ give \eqref{eq:ERn}, since $F\Fbar \le F$ on the negative half-line and $F\Fbar \le \Fbar$ on the positive half-line.
\end{proof}

When $\EE|X| < \infty$, \eqref{eq:ERn} makes $R_n$ negligible under both integral norms. More general conditions will require separate control of the tails.

For later use, when $\EE X_-^2 < \infty$ define
\[
\kappa(u, v) = \Cov\{X \wedge Q(u), X \wedge Q(v)\}, \qquad 0 < u, v < 1.
\]
We use the same notation $W$ for the centered Gaussian limits in the three spaces, specifying the space in each theorem. In $L^1(0,1)$, having covariance kernel $\kappa$ means that $\kappa \in L^1((0,1)^2)$ and
\[
\Cov\left(\int_0^1 hW, \int_0^1 kW\right) = \int_0^1 \int_0^1 h(u)k(v)\kappa(u, v)\,\mathrm{d}v\,\mathrm{d}u, \qquad h, k \in L^\infty(0,1).
\]
In $A(0,1)$ we require the same integrability of $\kappa$ and this identity only for $h = \1_{[0,s]}$, $k = \1_{[0,t]}$, interpreting the left side through $J_0 W$. In $C_0([0,1])$ we instead require pointwise covariance $\kappa$. Each convention determines a unique centered Gaussian law, when it exists: bounded linear functionals determine laws in $L^1$, and evaluations determine laws on the continuous primitive or path spaces.

\section{Exact conditions under the integral norms}\label{sec:integral}

Theorems~\ref{thm:alexiewicz} and~\ref{thm:l1} give the exact convergence conditions under the Alexiewicz and $L^1$ norms, respectively. Their proofs use the decomposition $W_n = S_n + R_n$, which separates convergence of the linear part from negligibility of the remainder. We first develop the tail conditions needed for both. The two integral norms share the same left-tail condition; their right-tail conditions differ.

\subsection{Tail conditions}\label{subsec:tails}

Recall $K(x) = \smallint_0^x \Fbar(t)\,\mathrm{d}t$. We use the conditions
\begin{gather*}
\EE X_-^2 < \infty, \tag*{\conddef{L}}\\
\EE X_+^{2/3} < \infty, \tag*{\conddef{R1}}\\
\int_0^\infty \Fbar(x)^{3/2}\,\mathrm{d}x < \infty, \tag*{\conddef{R2}}\\
\EE\{K(X_+)^2\} < \infty. \tag*{\conddef{R3}}
\end{gather*}
The first lemma gives an integral expression for the moment in \cond{R3} and the tail asymptotics used to control $R_n$.

\begin{lemma}[Right-tail asymptotics]\label{lem:tail-estimates}
For every distribution function $F$,
\begin{equation}\label{eq:K-square}
\EE\{K(X_+)^2\} = 2\int_0^\infty K(x)\Fbar(x)^2\,\mathrm{d}x.
\end{equation}
Under \cond{R3}, as $x \to \infty$,
\begin{equation}\label{eq:tail-limits}
x^{2/3}\Fbar(x) \longrightarrow 0, \qquad x^{-1/3}K(x) \longrightarrow 0, \qquad x^{1/3}\int_x^\infty \Fbar(t)^2\,\mathrm{d}t \longrightarrow 0.
\end{equation}
In particular, $\smallint_0^\infty \Fbar^2 < \infty$.
\end{lemma}

\begin{proof}
For $z \ge 0$, absolute continuity of $K$ gives $K(z)^2 = 2\smallint_0^z K(x)\Fbar(x)\,\mathrm{d}x$. Evaluating at $X_+$ and applying Tonelli's theorem proves \eqref{eq:K-square}. Now assume \cond{R3}. Monotonicity gives $K(t) \ge t\Fbar(t)$ for $t \ge 0$, and hence
\[
\frac{x^2}{4}\Fbar(x)^3 \le \int_{x/2}^x K(t)\Fbar(t)^2\,\mathrm{d}t \longrightarrow 0.
\]
This proves the first limit. Given $\varepsilon > 0$, choose $M$ such that $\Fbar(t) \le \varepsilon t^{-2/3}$ for $t \ge M$. Then $K(x) \le K(M) + 3\varepsilon x^{1/3}$ for $x \ge M$, proving the second limit. Finally, $a(x) = \sup_{t \ge x} t^{2/3}\Fbar(t)$ tends to zero, and
\[
x^{1/3}\int_x^\infty \Fbar(t)^2\,\mathrm{d}t \le a(x)^2 x^{1/3}\int_x^\infty t^{-4/3}\,\mathrm{d}t = 3a(x)^2.
\]
This proves the last limit and the integrability assertion.
\end{proof}

\begin{lemma}[Finite transformed second moment]\label{lem:K-moment}
The condition $\EE\{K(X)^2\} < \infty$ is equivalent to \cond{L} and \cond{R3}, and implies \cond{W}.
\end{lemma}

\begin{proof}
Since $\Fbar(t) \to 1$ as $t \to -\infty$, we have $K(x)/x \to 1$ as $x \to -\infty$. Thus $K(X)\1\{X < 0\}$ has a finite second moment exactly when $X_-$ does. The positive contribution is $K(X_+)$, giving the equivalence. Condition \cond{L} implies $\EE X_- < \infty$, and Lemma~\ref{lem:tail-estimates} supplies the other part of \cond{W}.
\end{proof}

\begin{proposition}[Comparison of right-tail conditions]\label{prop:conditions}
The implications
\[
\cond{R1} \implies \cond{R2} \implies \cond{R3}
\]
are strict. Condition \cond{R3} implies $\EE X_+^r < \infty$ for every $0 < r < 2/3$, but the converse also fails. All these distinctions occur within the family of nonnegative laws
\begin{equation}\label{eq:beta-family}
\Fbar_\beta(x) = (1+x)^{-2/3}\{\log(e+x)\}^{-\beta}, \qquad x \ge 0, \quad \beta \ge 0,
\end{equation}
for which
\begin{equation}\label{eq:beta-iff}
\cond{R1} \iff \beta > 1, \qquad \cond{R2} \iff \beta > \tfrac{2}{3}, \qquad \cond{R3} \iff \beta > \tfrac{1}{3}.
\end{equation}
Every law in this family satisfies \cond{W} and has finite moments of every order $0 < r < 2/3$, but an infinite mean.
\end{proposition}

\begin{proof}
Under \cond{R1}, put $M_1 = \EE X_+^{2/3}$. Markov's inequality gives $x^{2/3}\Fbar(x) \le M_1$, so
\[
\int_0^\infty \Fbar(x)^{3/2}\,\mathrm{d}x \le M_1^{1/2}\int_0^\infty x^{-1/3}\Fbar(x)\,\mathrm{d}x = \tfrac{3}{2}M_1^{3/2} < \infty.
\]
Under \cond{R2}, put $M_2 = \smallint_0^\infty \Fbar^{3/2}$. Monotonicity gives $K(x)\Fbar(x)^{1/2} \le \smallint_0^x \Fbar(t)^{3/2}\,\mathrm{d}t \le M_2$, so \eqref{eq:K-square} yields $\EE\{K(X_+)^2\} \le 2M_2^2 < \infty$. Under \cond{R3}, Lemma~\ref{lem:tail-estimates} gives $\Fbar(x) = o(x^{-2/3})$. Thus $\EE X_+^r = r\smallint_0^\infty x^{r-1}\Fbar(x)\,\mathrm{d}x < \infty$ whenever $0 < r < 2/3$.

For \eqref{eq:beta-family}, as $x \to \infty$,
\[
\Fbar_\beta(x) \sim x^{-2/3}(\log x)^{-\beta}, \qquad K_\beta(x) \coloneqq \int_0^x \Fbar_\beta(t)\,\mathrm{d}t \sim 3x^{1/3}(\log x)^{-\beta},
\]
where the second equivalence follows by l'H\^opital's rule. The three conditions therefore reduce to integrability at infinity of $x^{-1}(\log x)^{-\beta}$, $x^{-1}(\log x)^{-3\beta/2}$ and $x^{-1}(\log x)^{-3\beta}$, respectively. This proves \eqref{eq:beta-iff}; the other moment and domain claims follow from the same tail asymptotics. Taking $\beta = 3/4$, $1/2$ and $1/3$ disproves the three converse implications.
\end{proof}

In the Lorentz space notation of \citet[p.~3416]{Carcamo17}, \cond{R1} is $X_+ \in L^{2/3,2/3} = L^{2/3}$, whereas \cond{R2} is $X_+ \in L^{2/3,1}$. A finite right mean implies \cond{R2}, since $\Fbar^{3/2} \le \Fbar$. In particular, $\EE|X| < \infty$ implies \cond{W}, \cond{R2} and \cond{R3}.

\subsection{Remainder bounds and limit identification}\label{subsec:linearization-limit}

Under a finite absolute mean, \eqref{eq:ERn} already makes $R_n$ negligible. The next estimate also covers infinite means and supplies the remainder bounds needed to establish weak convergence and bootstrap consistency under both integral norms. Let $F_n^*$ be the empirical distribution function of $n$ conditionally independent draws from $F_n$. All probability statements involving $F_n^*$ below refer to the joint law of the sample and resample.

\begin{lemma}[Common remainder bound]\label{lem:remainder}
Assume \cond{W}. For $G \in \{F_n, F_n^*\}$, put $R_n^G(u) = \sqrt{n}\,\rho(u; G, F)$, $0 < u < 1$. Then $R_n^G \ge 0$ and
\begin{equation}\label{eq:remainder-norm}
\nA{R_n^G} = \nLone{R_n^G} = \frac{\sqrt{n}}{2}\int_\RR \{G(x) - F(x)\}^2\,\mathrm{d}x < \infty.
\end{equation}
For every $t, \varepsilon > 0$,
\begin{equation}\label{eq:remainder-tail}
\PP\left(\nLone{R_n^G} > \varepsilon + \frac{\sqrt{n}}{2}\int_t^\infty \Fbar(x)^2\,\mathrm{d}x\right) \le n\Fbar(t) + \frac{\EE X_- + K(t)}{\varepsilon\sqrt{n}}.
\end{equation}
If \cond{R3} also holds, then $\nLone{R_n^G} \to 0$ in probability for both choices of $G$. In particular, $W_n - S_n \to 0$ in probability under both integral norms.
\end{lemma}

\begin{proof}
Lemma~\ref{lem:decomposition} gives nonnegativity and \eqref{eq:remainder-norm}. The integral is finite because $G$ has finite support and \cond{W} holds. Conditional on the data, $nF_n^*(x)$ is binomial with parameters $n$ and $F_n(x)$. The conditional variance formula gives
\begin{equation}\label{eq:cond-var}
\EE\bigl[\{F_n^*(x) - F(x)\}^2\bigr] = \left(2 - \frac{1}{n}\right)\frac{F(x)\Fbar(x)}{n}.
\end{equation}
Indeed, the conditional mean is $F_n(x)$, $\EE[\{F_n(x) - F(x)\}^2] = F(x)\Fbar(x)/n$, and $\EE\{F_n(x)(1 - F_n(x))\} = (1 - 1/n)F(x)\Fbar(x)$. Consequently, for either choice of $G$, Tonelli's theorem yields
\[
\EE\left[\frac{\sqrt{n}}{2}\int_{-\infty}^t (G - F)^2\right] \le \frac{1}{\sqrt{n}}\int_{-\infty}^t F\Fbar \le \frac{\EE X_- + K(t)}{\sqrt{n}}.
\]
On the event $\max_{i \le n} X_i \le t$, both $F_n$ and $F_n^*$ equal one on $(t, \infty)$, so the remaining part of \eqref{eq:remainder-norm} equals $(\sqrt{n}/2)\smallint_t^\infty \Fbar^2$. The complementary event has probability at most $n\Fbar(t)$. Markov's inequality proves \eqref{eq:remainder-tail}. Under \cond{R3}, take $t = t_n = n^{3/2}$. The three limits in \eqref{eq:tail-limits} give
\[
n\Fbar(t_n) \longrightarrow 0, \qquad \frac{K(t_n)}{\sqrt{n}} \longrightarrow 0, \qquad \sqrt{n}\int_{t_n}^\infty \Fbar^2 \longrightarrow 0.
\]
This proves negligibility. For $G = F_n$, $R_n^G = R_n = W_n - S_n$, and $\nA{R_n} \le \nLone{R_n}$ gives the last assertion.
\end{proof}

The resample remainder in Lemma~\ref{lem:remainder} is expanded about the population distribution $F$. Subtracting the original-sample expansion will therefore leave $R_n^{F_n^*} - R_n$, which is also negligible under both integral norms.

Under $\EE\{K(X)^2\}<\infty$, the following lemma identifies every weak subsequential limit of $W_n$. It does not assert tightness.

\begin{lemma}[Identification of subsequential limits]\label{lem:limit-kernel}
Suppose $\EE\{K(X)^2\} < \infty$, and let $B$ be $L^1(0,1)$ or $A(0,1)$. Every weak subsequential limit of $W_n$ in $B$ is centered Gaussian with covariance kernel $\kappa$. For continuous linear functionals $\ell_1, \ell_2$ on $B$, its covariance is
\begin{equation}\label{eq:limit-cov}
\Cov\{\ell_1(W), \ell_2(W)\} = \EE\{\ell_1(\psi_X)\ell_2(\psi_X)\}.
\end{equation}
\end{lemma}

\begin{proof}
Lemma~\ref{lem:K-moment} gives \cond{L}, \cond{R3} and \cond{W}. By Lemma~\ref{lem:remainder}, every weak subsequential limit of $W_n$ is the corresponding limit of $S_n$. By Proposition~\ref{prop:process-decomposition}, the summands
$\psi_{X_i}$ are Borel random elements with Bochner mean zero,
and Lemma~\ref{lem:linear} gives
\[
\EE\lVert\psi_X\rVert_B^2 \le \EE\nLone{\psi_X}^2 \le \EE[\{|K(X)| + \EE|K(X)|\}^2] \le 4\EE\{K(X)^2\} < \infty.
\]
The scalar central limit theorem applied to $\ell(S_n)$ shows that $\ell(W)$ is centered normal for every continuous linear functional $\ell$, so $W$ is Gaussian. Expanding the variance of $(\ell_1+\ell_2)(W)$ gives
\eqref{eq:limit-cov}. Finally, $\EE\{\psi_X(u)\psi_X(v)\} = \kappa(u,v)$, and
\[
\int_0^1\int_0^1 \EE|\psi_X(u)\psi_X(v)|\,\mathrm{d}v\,\mathrm{d}u = \EE\nLone{\psi_X}^2 < \infty.
\]
Thus $\kappa\in L^1((0,1)^2)$. Applying Fubini's theorem to
\eqref{eq:limit-cov} gives the covariance kernel identity stated at the end of
Section~\ref{sec:setting}: for $B=L^1(0,1)$, the covariance
between $\smallint_0^1 hW$ and $\smallint_0^1 kW$ for bounded
$h,k$; for $B=A(0,1)$, the covariance between the primitive
values $(J_0W)(s)$ and $(J_0W)(t)$.
\end{proof}

\subsection{Convergence of the linear part}\label{subsec:linear-part}

Both sufficiency arguments treat $S_n$ directly as a normalized sum of the independent random elements $\psi_{X_i}$. In $L^1(0,1)$ we divide by the square root of the pointwise standard deviation and use the central limit theorem in the Hilbert space $L^2(0,1)$. In $A(0,1)$, the primitive of $S_n$ is obtained by applying a continuous linear map to the primitive of the empirical process of the variables $K(X_i)$.

\begin{lemma}[Linear process convergence]\label{lem:linear-process}
Under \cond{L} and \cond{R3}, $S_n$ converges weakly in $A(0,1)$. Under \cond{L} and \cond{R2}, it converges weakly in $L^1(0,1)$. In each case the limit is centered Gaussian with covariance kernel $\kappa$.
\end{lemma}

\begin{proof}
Both sets of assumptions imply \cond{W} and $\EE\{K(X)^2\} < \infty$, by Lemma~\ref{lem:K-moment} and Proposition~\ref{prop:conditions}. Once weak convergence of $S_n$ is shown, Lemma~\ref{lem:remainder} transfers it to $W_n$, and Lemma~\ref{lem:limit-kernel} identifies the limit as centered Gaussian with covariance kernel $\kappa$.

\emph{The $L^1$ norm.} For $0 < u < 1$ let $\sigma(u) = [\EE\{\psi_X(u)^2\}]^{1/2}$, the standard deviation of $X \wedge Q(u)$. If $y < 0$, then $|X \wedge y - y| \le X_-$, so $X \wedge y$ has standard deviation at most $(\EE X_-^2)^{1/2}$. If $y \ge 0$, then $X \wedge y = X \wedge 0 + \smallint_0^y \1\{X > t\}\,\mathrm{d}t$, and Minkowski's inequality in integral form bounds its standard deviation by $(\EE X_-^2)^{1/2} + \smallint_0^y \sqrt{F(t)\Fbar(t)}\,\mathrm{d}t$. Since $t < Q(u)$ if and only if $F(t) < u$, Tonelli's theorem gives
\[
\int_0^1 \sigma(u)\,\mathrm{d}u \le (\EE X_-^2)^{1/2} + \int_0^\infty \sqrt{F(t)}\,\Fbar(t)^{3/2}\,\mathrm{d}t < \infty
\]
under \cond{L} and \cond{R2}. Let $D = \{u : \sigma(u) > 0\}$. Tonelli's theorem gives $\EE\smallint_D \psi_X^2\sigma^{-1} = \smallint_D \sigma < \infty$, so $N = \{x : \smallint_D \psi_x^2\sigma^{-1} = \infty\}$ is a Borel set with $\PP(X \in N) = 0$. Put $\Psi_i = \psi_{X_i}\sigma^{-1/2}$ on $D$ when $X_i \notin N$, and $\Psi_i = 0$ otherwise. The map $(x,u) \mapsto \psi_x(u)$ is Borel, since $Q$ and $u \mapsto \EE\{X \wedge Q(u)\}$ are monotone, so $\sigma$ is Borel by Tonelli's theorem.
For each $h\in L^2(0,1)$, define the continuous linear functional
$\ell_h:L^2(0,1)\to\RR$ by
$\ell_h(g)=\smallint_0^1 g(u)h(u)\,\mathrm{d}u$.
Fubini's theorem shows that each $\ell_h(\Psi_1)$ is a real
random variable with mean zero. Since the functionals $\ell_h$
generate the Borel $\sigma$-field of $L^2(0,1)$, $\Psi_1$ is
a Borel random element of this space. Moreover,
$\EE\lVert\Psi_1\rVert_{L^2}^2=\smallint_D\sigma<\infty$,
and the zero means of all $\ell_h(\Psi_1)$ imply that
$\Psi_1$ has Bochner mean zero.

The Hilbert space $L^2(0,1)$ has type~2 \citep[p.~247]{LedouxTalagrand91}, so the central limit theorem holds for $\Psi_1$ \citep[Theorem~10.5]{LedouxTalagrand91}: $n^{-1/2}\sum_{i=1}^n \Psi_i$ converges weakly in $L^2(0,1)$ to a centered Gaussian limit. The multiplication map $Mh = \sigma^{1/2}h$ is continuous and linear from $L^2(0,1)$ into $L^1(0,1)$, with norm at most $(\smallint_0^1 \sigma)^{1/2}$ by the Cauchy--Schwarz inequality. Moreover $M\Psi_i = \psi_{X_i}$ almost surely, because $\EE\smallint_{(0,1)\setminus D} |\psi_X| \le \smallint_{(0,1)\setminus D}\sigma = 0$. Thus $S_n = M(n^{-1/2}\sum_{i=1}^n \Psi_i)$ almost surely, and the continuous mapping theorem gives weak convergence of $S_n$ in $L^1(0,1)$.

\emph{The Alexiewicz norm.} For $0 \le a \le c < 1$ put
\[
g_{a,c}(x) = \int_a^c \phi_x(u)\,\mathrm{d}u = \int_0^x \{(c - F(t))_+ - (a - F(t))_+\}\,\mathrm{d}t .
\]
For each $u$, $x \mapsto \phi_x(u)$ is nondecreasing, so $g_{a,c}$ is nondecreasing, and $|g_{a,c}| \le |K|$ by Lemma~\ref{lem:linear}. Integrating the Bochner mean gives $\smallint_a^c \psi_x = g_{a,c}(x) - \EE g_{a,c}(X)$, and hence
\begin{equation}\label{eq:primitive-linear}
(J_0 S_n)(u) = \frac{1}{\sqrt{n}}\sum_{i=1}^n \{g_{0,u}(X_i) - \EE g_{0,u}(X)\}, \qquad 0 \le u < 1.
\end{equation}

Put $Y=K(X)$ and $Y_i=K(X_i)$, and let $H$ and $H_n$ be the distribution function of $Y$ and the empirical cdf of $Y_1,\dots,Y_n$, respectively. Set $\mathbb H_n=\sqrt n(H_n-H)$. Since $\EE Y^2 < \infty$, Theorem~\ref{thm:empirical} gives $J\mathbb H_n \rightsquigarrow Z_K$ in $C_e$, with $Z_K$ centered Gaussian. We will transfer this convergence to $J_0S_n$ by constructing a continuous linear map $\Gamma:C_e\to C_0([0,1])$ such that $J_0S_n=\Gamma J\mathbb H_n$. The function $K \circ Q$ is nondecreasing on $(0,1)$, so $\bar k = \lim_{w \uparrow 1} K(Q(w))$ exists in $(-\infty, \infty]$. Define $\Gamma$ by
\[
(\Gamma f)(u) = -(1 - u)\int_0^u \frac{f(K(Q(w)))}{(1 - w)^2}\,\mathrm{d}w \quad (u < 1), \qquad (\Gamma f)(1) = -f(\bar k).
\]

For $f\in C_e$, the integral formula gives $(\Gamma f)(0)=0$ and continuity on $[0,1)$. To verify continuity at $1$, given $\varepsilon>0$, continuity of $f$ on $\ER$ gives $w_0\in(0,1)$ with $|f(K(Q(w)))-f(\bar k)|\le\varepsilon$ for $w>w_0$, and then $|(\Gamma f)(u)+uf(\bar k)|\le 2\nsup{f}(1-u)/(1-w_0)+\varepsilon$ for $u>w_0$. Letting $u\uparrow1$ and then $\varepsilon\downarrow0$ gives $(\Gamma f)(u)\to-f(\bar k)=(\Gamma f)(1)$, so $\Gamma f\in C_0([0,1])$. Linearity of $\Gamma$ is immediate, and the identity $(1-u)\smallint_0^u(1-w)^{-2}\,\mathrm{d}w=u$ gives $\nsup{\Gamma f}\le\nsup{f}$. Thus $\Gamma:C_e\to C_0([0,1])$ is a continuous linear map.

To verify the representation $J_0S_n=\Gamma J\mathbb H_n$, for $0 < w < 1$ put $k_w(x) = K(x \wedge Q(w)) - K(0 \wedge Q(w)) = \smallint_0^x \Fbar(t)\1\{F(t) < w\}\,\mathrm{d}t$, so that $|k_w| \le |K|$. For fixed $u < 1$ and $F(t) < u$, $(1 - u)\smallint_{F(t)}^u (1 - w)^{-2}\,\mathrm{d}w = (u - F(t))/\Fbar(t)$, so Fubini's theorem gives
\[
(1 - u)\int_0^u \frac{k_w(x)}{(1 - w)^2}\,\mathrm{d}w = \int_0^x (u - F(t))_+\,\mathrm{d}t = g_{0,u}(x).
\]
Since $K$ is nondecreasing and $K(0)=0$, we have $\chi_{K(Q(w))}(K(x))=k_w(x)$. Applying \eqref{eq:empirical-primitive} to the $Y_i$ gives $(J\mathbb H_n)(K(Q(w)))=-n^{-1/2}\sum_{i=1}^n\{k_w(X_i)-\EE k_w(X)\}$. Substitution into the definition of $\Gamma$ yields, for $0\le u<1$,
\[
\begin{aligned}
(\Gamma J\mathbb H_n)(u)
&=\frac{1-u}{\sqrt n}\sum_{i=1}^n\int_0^u
  \frac{k_w(X_i)-\EE k_w(X)}{(1-w)^2}\,\mathrm{d}w\\
&=\frac{1}{\sqrt n}\sum_{i=1}^n\{g_{0,u}(X_i)-\EE g_{0,u}(X)\}
=(J_0S_n)(u).
\end{aligned}
\]
The second equality uses the preceding integral identity and Fubini's theorem to interchange expectation and integration in $w$. The last equality is \eqref{eq:primitive-linear}. Continuity extends the identity to $u=1$.

Since $\Gamma$ is continuous, the continuous mapping theorem gives $J_0S_n\rightsquigarrow\Gamma Z_K$ in $C_0([0,1])$. The inverse isometry $J_0^{-1}$ then gives weak convergence of $S_n$ in $A(0,1)$.
\end{proof}

The integral bound on $\sigma$ above is related to the empirical $L^1$ criterion of \citet[Theorem~2.1(a)]{delBarrioGineMatran99}. If $H_+$ is the distribution function of $K(X_+)$, the change of variables $y=K(x)$ gives $\smallint_0^\infty\sqrt{H_+(y)(1-H_+(y))}\,\mathrm{d}y=\smallint_0^\infty\sqrt{F(x)}\,\Fbar(x)^{3/2}\,\mathrm{d}x$, which is finite under \cond{R2}. Through this transformation, their theorem yields convergence of the positive half-line part of $S_n$. The $L^1$ proof above treats $S_n$ directly using the Hilbert-space central limit theorem.

\subsection{Exact condition under the Alexiewicz norm}\label{subsec:alexiewicz}

Lemma~\ref{lem:linear-process} gives weak convergence of the linear term $S_n$ in $A(0,1)$ when $\EE\{K(X)^2\}<\infty$. The remainder bound in Lemma~\ref{lem:remainder} then yields weak convergence of $W_n=S_n+R_n$ in $A(0,1)$. For necessity, we examine the signed area $U_n(1)=(J_0W_n)(1)$, which is tight if $W_n$ is tight in $A(0,1)$, by continuity of the map $f\mapsto(J_0f)(1)$. The endpoint identity \eqref{eq:endpoint} expresses the area as a normalized sum of $K(X_i)$ plus a nonnegative remainder. By Lemma~\ref{lem:tight-sums}, the normalized sum fails to be tight if $\EE\{K(X)^2\}=\infty$. However, the remainder can offset negative fluctuations of the normalized sum, so non-tightness of the latter does not directly imply non-tightness of the area. The following lemma nevertheless shows that, under the domain condition \cond{W}, tightness of the area requires $\EE\{K(X)^2\}<\infty$.

\begin{lemma}[Area tightness]\label{lem:two-sample}
Assume \cond{W} and $\EE\{K(X)^2\} = \infty$. For every deterministic real sequence $(c_n)$ and every $r > 0$,
\begin{equation}\label{eq:two-sample}
\liminf_{n \to \infty} \PP\{|U_n(1) - c_n| > r\} \ge \frac{1}{24}.
\end{equation}
In particular, no deterministic centering makes $U_n(1)$ tight.
\end{lemma}

\begin{proof}
Let $X_1',\dots,X_n'$ be an independent copy of the sample, with empirical quantile function $Q_n'$, empirical survival function $\Fbar_n'$, and primitive $U_n'$. For the empirical distribution, the layer-cake formulas used in the proof of Lemma~\ref{lem:domain} give
\[
\int_0^1(1-v)Q_n(v)\,\mathrm{d}v
=\frac12\int_\RR\{\Fbar_n(x)^2-\1\{x<0\}\}\,\mathrm{d}x.
\]
The same identity holds for the primed sample, and all integrals are finite because both empirical distributions have bounded support. The population curve cancels in $U_n-U_n'$, so Fubini's theorem and subtraction of these identities yield
\begin{equation}\label{eq:Un1}
D_n\coloneqq U_n(1)-U_n'(1)
=\frac{\sqrt n}{2}\int_\RR\{\Fbar_n(x)^2-\Fbar_n'(x)^2\}\,\mathrm{d}x.
\end{equation}
Put $\bar H_n=(\Fbar_n+\Fbar_n')/2$ and $\widehat K_n(x)=\smallint_0^x\bar H_n(t)\,\mathrm{d}t$. Factoring the difference of squares in \eqref{eq:Un1} and expanding the difference of empirical survival functions gives
\begin{equation}\label{eq:Dn}
\begin{aligned}
D_n&=\sqrt n\int_\RR\bar H_n(t)\{\Fbar_n(t)-\Fbar_n'(t)\}\,\mathrm{d}t\\
&=\frac1{\sqrt n}\sum_{i=1}^n\int_\RR\bar H_n(t)
  [\1\{t<X_i\}-\1\{t<X_i'\}]\,\mathrm{d}t\\
&=\frac1{\sqrt n}\sum_{i=1}^n\Delta_{ni},\qquad
  \Delta_{ni}:=\widehat K_n(X_i)-\widehat K_n(X_i').
\end{aligned}
\end{equation}

Let $\varepsilon_1, \dots, \varepsilon_n$ be independent Rademacher signs, independent of the samples. Swapping $X_i$ and $X_i'$ when $\varepsilon_i = -1$ preserves the joint law of the two samples and leaves $\widehat K_n$ unchanged. Thus $D_n$ has the law of $D_n^\varepsilon = n^{-1/2}\sum_i \varepsilon_i\Delta_{ni}$. Conditional on the samples, the second moment of $D_n^\varepsilon$ is $\widehat V_n := n^{-1}\sum_i \Delta_{ni}^2$, and the fourth moment is at most $3\widehat V_n^2$. Writing $\PP_\varepsilon$ for probability conditional on the samples, the Paley--Zygmund inequality applied to $(D_n^\varepsilon)^2$ gives, whenever $\widehat V_n>0$,
\[
\PP_\varepsilon\bigl((D_n^\varepsilon)^2>\widehat V_n/2\bigr)
\ge\frac{(1-1/2)^2\widehat V_n^2}{3\widehat V_n^2}
=\frac1{12}.
\]
Let $r>0$. If $\widehat V_n>8r^2$, the event on the left implies $|D_n^\varepsilon|>2r$. Averaging over the samples and using the equality in law of $D_n^\varepsilon$ and $D_n$ gives
\begin{equation}\label{eq:PZ}
\PP(|D_n| > 2r) \ge \frac{1}{12}\PP(\widehat V_n > 8r^2).
\end{equation}

We show that $\widehat V_n \to \infty$ in probability. For fixed $M > 0$, let $\delta_{n,M} = \sup_{|x| \le M} |\widehat K_n(x) - K(x)|$. Since $\bar H_n$ is the empirical survival function of $2n$ independent observations,
\[
\EE\delta_{n,M} \le \int_{-M}^M \EE |\bar H_n(x) - \bar F(x)|\,\mathrm{d}x \le \int_{-M}^M \sqrt{\frac{F(x)\Fbar(x)}{2n}}\,\mathrm{d}x \le \frac{M}{\sqrt{2n}} \longrightarrow 0.
\]
On $\{|X_i|, |X_i'| \le M\}$, $\Delta_{ni}$ differs from $K(X_i) - K(X_i')$ by at most $2\delta_{n,M}$. Thus,
\[
\widehat V_n \ge \frac{1}{n}\sum_{i=1}^n \{K(X_i) - K(X_i')\}^2\1\{|X_i|, |X_i'| \le M\} + o_P(1).
\]
The average converges almost surely to
\[
v_M = \EE[\{K(X) - K(X')\}^2\1\{|X|, |X'| \le M\}].
\]
Lemma~\ref{lem:linear} gives $\EE|K(X)| < \infty$, while $\EE\{K(X)^2\} = \infty$, so monotone convergence gives $v_M \uparrow \infty$. Hence $\widehat V_n \to \infty$ in probability.

Finally, the triangle inequality shows that $|D_n|>2r$ implies $|U_n(1)-c_n|>r$ or $|U_n'(1)-c_n|>r$. Therefore, since $U_n(1)$ and $U_n'(1)$ have the same distribution, \eqref{eq:PZ} gives
\[
\frac1{12}\PP(\widehat V_n>8r^2)
\le\PP(|D_n|>2r)
\le2\PP(|U_n(1)-c_n|>r).
\]
Dividing by $2$ and taking lower limits proves \eqref{eq:two-sample}, since $\PP(\widehat V_n>8r^2)\to1$.
\end{proof}

The following theorem combines Lemma~\ref{lem:two-sample} with the convergence of $S_n$ established in Lemma~\ref{lem:linear-process} and the remainder bound in Lemma~\ref{lem:remainder}. Tightness of the signed area $U_n(1)$ is equivalent to tightness of $W_n$ in $A(0,1)$, and either implies weak convergence of $W_n$ to its Gaussian limit.

\begin{theorem}[Exact Alexiewicz condition]\label{thm:alexiewicz}
Assume \cond{W}. The following are equivalent:
\begin{enumerate}[label=\textup{(\roman*)}]
\item $\EE\{K(X)^2\} < \infty$, equivalently \cond{L} and \cond{R3};
\item $W_n$ converges weakly in $A(0,1)$;
\item $W_n$ is tight in $A(0,1)$;
\item $U_n(1)$ is tight in $\RR$.
\end{enumerate}
Under these conditions, $W_n \rightsquigarrow W$ in $A(0,1)$, where $W$ is centered Gaussian with covariance kernel $\kappa$, and $U_n \rightsquigarrow J_0 W$ in $C_0([0,1])$. Moreover,
\begin{equation}\label{eq:endpoint-limit}
U_n(1) \rightsquigarrow N(0, \Var K(X)),
\end{equation}
with positive variance unless $X$ is almost surely constant.
\end{theorem}

\begin{proof}
Lemma~\ref{lem:K-moment} gives the equivalence in (i). Lemmas~\ref{lem:linear-process} and~\ref{lem:remainder} give (i)$\Rightarrow$(ii), with the stated Gaussian limit. Weak convergence implies tightness in the separable Banach space $A(0,1)$, giving (ii)$\Rightarrow$(iii). The map $f \mapsto (J_0 f)(1)$ is continuous, so (iii)$\Rightarrow$(iv), and Lemma~\ref{lem:two-sample} gives (iv)$\Rightarrow$(i). The primitive convergence follows from the isometry $J_0$. Equation~\eqref{eq:endpoint}, the scalar central limit theorem and Lemma~\ref{lem:remainder} give \eqref{eq:endpoint-limit}. Finally, $K$ is strictly increasing on $(-\infty, \beta_F] \cap \RR$, which contains $X$ almost surely. Thus $K(X)$ is nonconstant whenever $X$ is nonconstant.
\end{proof}

The signed area
$U_n(1)=\sqrt n\smallint_0^1(1-v)(Q_n(v)-Q(v))\,\mathrm{d}v$
is a normalized $L$-statistic with weight $1-v$. Necessary and
sufficient conditions for asymptotic normality of scalar
$L$-statistics were studied by \citet{MasonShorack92}, while
\citet{LiRaoTomkins01} obtain limit theorems for bounded smooth
weights, including applications to Gini's mean difference.
Theorem~\ref{thm:alexiewicz} connects this scalar theory with
process convergence: under \cond{W}, the condition
$\EE\{K(X)^2\}<\infty$ governing tightness of the signed area
is also the exact condition for weak convergence of the entire
integrated quantile process in $A(0,1)$.

\subsection{Exact condition under the \texorpdfstring{$L^1$}{L1} norm}\label{subsec:l1}

Under the $L^1$ norm, tightness of the signed area remains
necessary but is no longer sufficient for weak convergence of
the process. The following theorem retains the left-tail
condition \cond{L} and replaces \cond{R3} with the stronger
right-tail condition \cond{R2}. To establish necessity, we examine integrals of $W_n$ over disjoint intervals approaching $u=1$. The sums of their absolute
values are bounded by $\nLone{W_n}$, so tightness in $L^1(0,1)$
requires these sums to be bounded in probability, uniformly
over the number of intervals.

\begin{theorem}[Exact $L^1$ condition]\label{thm:l1}
Assume \cond{W}. The following are equivalent:
\begin{enumerate}[label=\textup{(\roman*)}]
\item \cond{L} and \cond{R2};
\item $W_n$ converges weakly in $L^1(0,1)$;
\item $W_n$ is tight in $L^1(0,1)$.
\end{enumerate}
Under these conditions, $W_n \rightsquigarrow W$ in $L^1(0,1)$, where $W$ is centered Gaussian with covariance kernel $\kappa$.
\end{theorem}

\begin{proof}
Lemmas~\ref{lem:linear-process} and~\ref{lem:remainder} give (i)$\Rightarrow$(ii), and (ii)$\Rightarrow$(iii) follows from the separability and completeness of $L^1(0,1)$.

Suppose (iii) holds. Since $f\mapsto\smallint_0^1 f$ is continuous on $L^1(0,1)$, the signed area $U_n(1)$ is tight. Lemmas~\ref{lem:two-sample} and~\ref{lem:K-moment} then give $\EE\{K(X)^2\}<\infty$, hence \cond{L} and \cond{R3}. By Prokhorov's theorem, $W_{n_j}\rightsquigarrow W$ in $L^1(0,1)$ along a subsequence. Lemma~\ref{lem:limit-kernel} shows that $W$ is centered Gaussian and satisfies \eqref{eq:limit-cov}. Put $U=J_0W$.

For $0<a<c<1$, let $g_{a,c}$ be the nondecreasing function in the proof of Lemma~\ref{lem:linear-process}, so that $|g_{a,c}|\le|K|$. Since $\smallint_a^c\psi_X=g_{a,c}(X)-\EE g_{a,c}(X)$, applying \eqref{eq:limit-cov} to the continuous linear functional $f\mapsto\smallint_a^c f$ on $L^1(0,1)$ shows that $U(c)-U(a)$ is centered normal with variance $\Var g_{a,c}(X)$.

Choose $y_0 \in \RR$ with $p = F(y_0) > 0$. If $x \le y_0$ and $x' \ge Q(c)$, then
\[
g_{a,c}(x') - g_{a,c}(x) = \int_a^c (Q(u) - x)_+\,\mathrm{d}u \ge \int_a^c (Q(u) - y_0)_+\,\mathrm{d}u \ge (c - a)(Q(a) - y_0)_+.
\]
Let $X'$ be an independent copy of $X$. On each of the events
$\{X\le y_0,\ X'\ge Q(c)\}$ and $\{X'\le y_0,\ X\ge Q(c)\}$,
the preceding bound gives
$|g_{a,c}(X)-g_{a,c}(X')|\ge(c-a)(Q(a)-y_0)_+$.
If $Q(a)>y_0$, these events are disjoint, and independence shows
that each has probability $p\,\PP(X\ge Q(c))\ge p(1-c)$. Thus
\begin{equation}\label{eq:var-g}
\Var g_{a,c}(X) = \tfrac{1}{2}\EE[\{g_{a,c}(X) - g_{a,c}(X')\}^2] \ge p(1 - c)(c - a)^2(Q(a) - y_0)_+^2.
\end{equation}
If $Q(a)\le y_0$, the lower bound is zero and the inequality is immediate.

Put $a_k = 1 - 2^{-k}$ and let $s_k$ be the standard deviation of $G_k = U(a_{k+1}) - U(a_k)$, $k \ge 1$. Then
\begin{equation}\label{eq:sk}
s_k \ge \sqrt{p}\,2^{-3(k+1)/2}(Q(a_k) - y_0)_+.
\end{equation}
We claim that $\sum_k s_k < \infty$. Otherwise, for $S_N = \sum_{k=1}^N |G_k|$, Gaussianity and Minkowski's inequality give
\[
\EE S_N = \sqrt{2/\pi}\sum_{k=1}^N s_k \longrightarrow \infty, \qquad \EE S_N^2 \le \left(\sum_{k=1}^N s_k\right)^2.
\]
The Paley--Zygmund inequality yields $\PP(S_N > \EE S_N/2) \ge 1/(2\pi)$ whenever $\EE S_N > 0$. On the other hand,
\[
S_N=\sum_{k=1}^N\left|\int_{a_k}^{a_{k+1}}W(u)\,\mathrm{d}u\right|
\le\nLone{W}<\infty\qquad\text{almost surely}.
\]
Choosing $N$ with $\EE S_N>2r$ therefore gives $\PP(\nLone{W}>r)\ge1/(2\pi)$. Letting $r\to\infty$ contradicts the almost sure finiteness of $\nLone{W}$, proving the claim.

On $[a_k, a_{k+1})$, $Q(u) \le Q(a_{k+1})$ and $\sqrt{1 - u} \le 2^{-k/2}$. Hence
\begin{align*}
\int_{1/2}^1 (Q(u) - y_0)_+\sqrt{1 - u}\,\mathrm{d}u &\le \sum_{k \ge 1} 2^{-3k/2-1}(Q(a_{k+1}) - y_0)_+ \\
&\le \frac{4}{\sqrt{p}}\sum_{k \ge 2} s_k < \infty.
\end{align*}
Since $Q_+ \le (Q - y_0)_+ + (y_0)_+$ and $Q_+$ is bounded on $(0, 1/2]$, Tonelli's theorem now gives
\begin{equation}\label{eq:R2-from-tight}
\begin{aligned}
\frac{2}{3}\int_0^\infty \Fbar(x)^{3/2}\,\mathrm{d}x
&=\int_0^\infty\int_0^1\1\{F(x)<u\}\sqrt{1-u}\,\mathrm{d}u\,\mathrm{d}x\\
&=\int_0^1 Q(u)_+\sqrt{1-u}\,\mathrm{d}u<\infty.
\end{aligned}
\end{equation}
This is \cond{R2}. Thus (i) holds.
\end{proof}

Theorems~\ref{thm:alexiewicz} and~\ref{thm:l1} show that weak
convergence under the Alexiewicz norm need not imply tightness
under the $L^1$ norm. For the logarithmic family
\eqref{eq:beta-family}, $\beta=1/2$ gives an explicit example:
$W_n$ converges weakly in $A(0,1)$ but is not tight in
$L^1(0,1)$. At $\beta=3/4$, convergence holds under both norms
even though $\EE X_+^{2/3}=\infty$, showing that the sufficient
moment condition \cond{R1} is unnecessary for either limit.

\subsection{A finite mean}\label{subsec:finite-mean}

When $\EE|X| < \infty$, the two right-tail criteria hold automatically, and the two integral norms have the same convergence condition.

\begin{corollary}[Finite mean]\label{cor:finite-mean}
Assume $\EE|X| < \infty$. For either $B = L^1(0,1)$ or $B = A(0,1)$, weak convergence of $W_n$ in $B$, tightness of $W_n$ in $B$, tightness of $U_n(1)$, and $\EE X_-^2 < \infty$ are equivalent. Under these conditions the process limits have covariance kernel $\kappa$, and \eqref{eq:endpoint-limit} holds. In particular, both process limits hold for every nonnegative $X$ with finite mean, without a finite-variance assumption.
\end{corollary}

\begin{proof}
A finite mean implies \cond{W} and \cond{R2}; also $0 \le K(X_+) \le \EE X_+$. Condition \cond{L} therefore gives $L^1$ weak convergence by Theorem~\ref{thm:l1}, hence Alexiewicz weak convergence and tightness of the area $U_n(1)$. For the converse it suffices to use the area directly. By \eqref{eq:endpoint} and \eqref{eq:ERn},
\[
U_n(1) = \frac{1}{\sqrt{n}}\sum_{i=1}^n \{K(X_i) - \EE K(X)\} + o_P(1).
\]
If $U_n(1)$ is tight, Lemma~\ref{lem:tight-sums} gives $\EE\{K(X)^2\} < \infty$, and Lemma~\ref{lem:K-moment} gives \cond{L}. Tightness in either process space implies tightness of the area, completing the equivalences. The stated limits follow from Theorems~\ref{thm:alexiewicz} and~\ref{thm:l1}.
\end{proof}

\section{Exact conditions under the uniform norm}\label{sec:uniform}

Throughout this section assume $\EE|X|<\infty$. The quantile process $\mathbb Q_n=\sqrt n(Q_n-Q)$ then belongs to $L^1(0,1)\subset A(0,1)$, and
\[
W_n=J_0\mathbb Q_n,\qquad \nsup{W_n}=\nA{\mathbb Q_n}.
\]
Thus weak convergence of the integrated quantile process under the uniform norm is equivalent to weak convergence of the quantile process under the Alexiewicz norm. We obtain the exact condition for weak convergence by differentiating the inverse map between Alexiewicz spaces and applying Theorem~\ref{thm:empirical}.

\subsection{Convex duality}\label{subsec:duality}

Let $D^1$ be the set of cdfs with a finite absolute first moment, and let $D_F^1$ consist of those $G\in D^1$ whose probability measures are supported on $[\alpha_F,\beta_F]\cap\RR$. Set
\[
\widetilde G=G-\1_{[0,\infty)},\qquad \widetilde D_F^1=\{\widetilde G:G\in D_F^1\}\subset L^1(\RR)\subset A.
\]
The modification places the cdf in the domain of the primitive map $J$. Write
\begin{equation}\label{eq:HG}
H_G(x)=\int_{-\infty}^x G(t)\,\mathrm dt=(J\widetilde G)(x)+x_+,\qquad x\in\RR.
\end{equation}
For $G\in D_F^1$ we extend its left quantile by $G^{-1}(0)=\alpha_F$ and $G^{-1}(1)=\beta_F$, using the endpoints of $F$ even when the support of $G$ is smaller. These endpoint choices do not affect integrals of the quantile function.

The conjugacy between integrated distribution and quantile functions is classical. \citet[Theorem~3.1 and Corollary~3.3]{OgryczakRuszczynski02} give the conjugacy and the quantile characterization of maximizers for integrable laws. \citet[Theorem~3 and p.~293]{GushchinBorzykh17} develop the integrated quantile formulation, including the normalization appropriate to a finite negative part. The same duality underlies the shape-preserving Lorenz estimators of \citet[Lemma~1]{DentchevaPenev10}. We give a direct proof of the identity with the normalization and endpoint conventions needed for our differentiability argument.

\begin{proposition}[Integrated distribution/quantile duality]\label{prop:duality}
For $G\in D^1$,
\begin{equation}\label{eq:duality}
(J_0G^{-1})(u)=\sup_{x\in\RR}\{ux-H_G(x)\},\qquad 0\le u\le1.
\end{equation}
For $0<u<1$, the maximizers are exactly the $x$ satisfying $G(x-)\le u\le G(x)$. In particular, $G^{-1}(u)$ is a maximizer.
\end{proposition}

\begin{proof}
Put $q=G^{-1}$. For $x\in\RR$, Tonelli's theorem gives
\[
H_G(x)
=\int_{-\infty}^x\int_0^1\1\{q(v)\le t\}\,\mathrm dv\,\mathrm dt\\
=\int_0^1(x-q(v))_+\,\mathrm dv,
\]
and consequently
\[
H_G(x)\ge\int_0^u(x-q(v))\,\mathrm dv
=ux-\int_0^u q(v)\,\mathrm dv.
\]
Thus $ux-H_G(x)\le(J_0q)(u)$ for every $x\in\RR$.
For $0<u<1$, equality holds at $x=q(u)$: by monotonicity of $q$,
the integrand $(x-q(v))_+$ equals $x-q(v)$ for $v<u$ and
vanishes for $v>u$. At $u=0$ the supremum is zero, since $H_G(x)\to0$ as $x\to-\infty$. At $u=1$, $x-H_G(x)=\smallint_0^1(x\wedge q(v))\,\mathrm dv$ increases to $\smallint_0^1 q(v)\,\mathrm dv$ as $x\to\infty$. These observations prove \eqref{eq:duality}. Finally, $x\mapsto ux-H_G(x)$ is concave, with left and right derivatives $u-G(x-)$ and $u-G(x)$. It attains its maximum at $x$ exactly when the left derivative is nonnegative and the right derivative is nonpositive, that is, $G(x-)\le u\le G(x)$.
\end{proof}

\subsection{Uniform Hadamard differentiability of inversion}\label{subsec:differentiability}

Define $\Upsilon:\widetilde D_F^1\to A(0,1)$ by $\Upsilon(\widetilde G)=G^{-1}$. Uniform Hadamard differentiability at $\widetilde F$ tangentially to $A$ means that a continuous linear map $\Upsilon'_{\widetilde F}:A\to A(0,1)$ satisfies
\begin{equation}\label{eq:hadamard}
\left\|\frac{\Upsilon(\widetilde G_n+t_ng_n)-\Upsilon(\widetilde G_n)}{t_n}-\Upsilon'_{\widetilde F}(g)\right\|_A\longrightarrow0
\end{equation}
whenever $t_n>0$, $t_n\to0$, $\widetilde G_n\to\widetilde F$ and $g_n\to g$ in $A$, and both $\widetilde G_n$ and $\widetilde G_n+t_ng_n$ belong to $\widetilde D_F^1$. Taking $\widetilde G_n=\widetilde F$ gives ordinary Hadamard differentiability.

\begin{theorem}[Uniform Hadamard differentiability of inversion]\label{thm:inverse}
If $F\in D^1$ and $Q$ is continuous on $(0,1)$, then $\Upsilon$ is uniformly Hadamard differentiable at $\widetilde F$ tangentially to $A$, with
\begin{equation}\label{eq:derivative}
\Upsilon'_{\widetilde F}(g)=J_0^{-1}\bigl((Jg)(\alpha_F)-(Jg)\circ Q\bigr),\qquad g\in A.
\end{equation}
This linear map satisfies $\nA{\Upsilon'_{\widetilde F}(g)}\le2\nA{g}$.
\end{theorem}

\begin{proof}
Continuity of $Q$ on $(0,1)$ and its endpoint limits make $Q:[0,1]\to\ER$ continuous. For each $g\in A$, $f=Jg\in C_e$, so $f(\alpha_F)-f\circ Q\in C_0([0,1])$ and its uniform norm is at most $2\nsup{f}=2\nA{g}$. This verifies that \eqref{eq:derivative} defines a continuous linear map on $A$.

Now take sequences as in \eqref{eq:hadamard}, and let $R_n\in D_F^1$ satisfy $\widetilde R_n=\widetilde G_n+t_ng_n$. Write $f_n=Jg_n$, $q_n=G_n^{-1}$ and $r_n=R_n^{-1}$. Then $f_n\to f$ uniformly on $\ER$, and
\[
H_{R_n}=H_{G_n}+t_nf_n,\qquad H_{G_n}\to H_F,\quad H_{R_n}\to H_F,
\]
with both convergences uniform on $\RR$. Since $G_n$ and $R_n$ vanish to the left of $\alpha_F$, their primitive difference is zero there and at $\alpha_F$. Thus $f_n(\alpha_F)=f(\alpha_F)=0$, also when $\alpha_F=-\infty$.

Fix $0<u<1$. By Proposition~\ref{prop:duality}, $q_n(u)$ maximizes $ux-H_{G_n}(x)$, and $Q(u)$ maximizes $ux-H_F(x)$. The latter maximizer is unique: two distinct maximizers would give a flat stretch of $F$ at level $u$ and hence a jump of $Q$ at $u$. Moreover, $H_F(x)=x_++(J\widetilde F)(x)$ with $J\widetilde F$ bounded, so $ux-H_F(x)\to-\infty$ as $x\to\pm\infty$. Uniform convergence of $H_{G_n}-H_F$ therefore confines all maximizers to a fixed compact interval for large $n$. For any convergent subsequence $x_j=q_{n_j}(u)\to x_*$, maximality gives
\[
ux_j-H_{G_{n_j}}(x_j)\ge uy-H_{G_{n_j}}(y),\qquad y\in\RR.
\]
Uniform convergence of $H_{G_n}$ to $H_F$ and continuity of $H_F$
give $H_{G_{n_j}}(x_j)\to H_F(x_*)$. Passing to the limit yields
$ux_*-H_F(x_*)\ge uy-H_F(y)$ for every $y\in\RR$.
Thus $x_*=Q(u)$ by uniqueness. If $q_n(u)$ did not converge to $Q(u)$,
a subsequence would satisfy $|q_{n_j}(u)-Q(u)|\ge\varepsilon$ for some
$\varepsilon>0$. Compactness would yield a convergent sub-subsequence
whose limit is still at least $\varepsilon$ from $Q(u)$, a contradiction.
Hence $q_n(u)\to Q(u)$. The same argument applied to $R_n$
gives $r_n(u)\to Q(u)$.

To control the endpoints, let $\tau:\ER\to[0,1]$ be an increasing
homeomorphism. The nondecreasing functions $\tau\circ q_n$ and
$\tau\circ r_n$ converge pointwise to the continuous function
$\tau\circ Q$, including at $0$ and $1$ by our fixed endpoint
convention. These convergences are therefore uniform.
Uniform continuity of $f\circ\tau^{-1}$ consequently gives
\[
\sup_{u\in[0,1]}|f(q_n(u))-f(Q(u))|
+\sup_{u\in[0,1]}|f(r_n(u))-f(Q(u))|\longrightarrow0.
\]
For $0<u<1$, evaluating $ux-H_{R_n}(x)$ at $x=q_n(u)$ and
$ux-H_{G_n}(x)$ at $x=r_n(u)$, and using
$H_{R_n}=H_{G_n}+t_nf_n$, gives
\[
\begin{aligned}
(J_0r_n)(u)&\ge uq_n(u)-H_{R_n}(q_n(u))
=(J_0q_n)(u)-t_nf_n(q_n(u)),\\
(J_0q_n)(u)&\ge ur_n(u)-H_{G_n}(r_n(u))
=(J_0r_n)(u)+t_nf_n(r_n(u)).
\end{aligned}
\]
Rearranging and dividing by $t_n>0$ yields
\begin{equation}\label{eq:sandwich}
-f_n(q_n(u))\le\frac{(J_0r_n)(u)-(J_0q_n)(u)}{t_n}\le-f_n(r_n(u)),\qquad 0<u<1.
\end{equation}
Both bounds converge uniformly to $-f\circ Q=f(\alpha_F)-f\circ Q$. The middle expression and its limit are continuous on $[0,1]$, so the convergence extends to the endpoints. The isometry $J_0$ proves \eqref{eq:hadamard}.
\end{proof}

When $Q$ is locally absolutely continuous with density $q$, the derivative has a familiar form. For any Lebesgue integrable direction $g$, a change of variables gives
\[
\int_0^u g(Q(v))q(v)\,\mathrm dv=\int_{\alpha_F}^{Q(u)}g(x)\,\mathrm dx,\qquad \int_0^1|g(Q(v))|q(v)\,\mathrm dv\le\nLone{g}.
\]
Thus \eqref{eq:derivative} is represented by the $L^1$ function $-(g\circ Q)q$. Under local absolute continuity of $Q$, \citet[Theorem~2.1]{BeareKaji25} establish Hadamard differentiability with the $L^1$ norm on both domain and range, tangentially to the integrable c\`adl\`ag functions $g=\gamma\circ F$ with $\gamma\in C[0,1]$ and $\gamma(0)=\gamma(1)=0$. The two derivatives agree on that tangent space. Theorem~\ref{thm:inverse} uses weaker norms and requires only continuity of $Q$.

The $L^1$ range conclusion cannot be retained when perturbations are measured only in the Alexiewicz norm. For $F$ uniform on $[0,1]$, put $g_n(x)=\sin(2\pi nx)\1_{[0,1]}(x)$ and $t_n=(4\pi n)^{-1}$. Then $\nA{g_n}=(\pi n)^{-1}\to0$, and $G_n=F+t_ng_n$ is a cdf with density $1+\tfrac12\cos(2\pi nx)\ge\tfrac12$ on $[0,1]$. Substituting $u=G_n(x)$ gives
\[
\left\|\frac{G_n^{-1}-Q}{t_n}\right\|_1=\int_0^1|\sin(2\pi nx)|\{1+\tfrac12\cos(2\pi nx)\}\,\mathrm dx=\frac2\pi,
\]
which excludes an $L^1$ Hadamard derivative at the zero direction.

\subsection{Exact condition under the uniform norm}\label{subsec:exact-uniform}

Combining Theorems~\ref{thm:empirical} and~\ref{thm:inverse}
with the functional delta method gives weak convergence of
$W_n$ under the uniform norm when $\EE X^2<\infty$ and $Q$
is continuous on $(0,1)$. The following theorem shows that
these conditions are also necessary for tightness. The moment
condition is forced by tightness of the endpoint value
$W_n(1)=\sqrt n(\overline X_n-\EE X)$, while a jump of $Q$
produces nonvanishing oscillations on shrinking intervals,
incompatible with tightness in $C_0([0,1])$.

\begin{theorem}[Exact uniform condition]\label{thm:uniform}
Assume $\EE|X|<\infty$. The following are equivalent:
\begin{enumerate}[label=\textup{(\roman*)}]
\item $W_n$ converges weakly in $C_0([0,1])$;
\item $W_n$ is tight in $C_0([0,1])$;
\item $\EE X^2<\infty$ and $Q$ is continuous on $(0,1)$.
\end{enumerate}
The same equivalences hold with $\mathbb Q_n$ in $A(0,1)$ in place of $W_n$ in $C_0([0,1])$. Under these conditions, $W_n\rightsquigarrow W=-Z\circ Q$ in $C_0([0,1])$, where $Z$ is the Gaussian limit in Theorem~\ref{thm:empirical}. In particular,
\begin{equation}\label{eq:unif-cov}
\Cov\{W(u),W(v)\}=\Cov\{X\wedge Q(u),X\wedge Q(v)\},\qquad u,v\in(0,1].
\end{equation}
Equivalently, $\mathbb Q_n\rightsquigarrow J_0^{-1}W$ in $A(0,1)$.
\end{theorem}

\begin{proof}
Suppose (iii) holds. Almost surely the observations lie in $[\alpha_F,\beta_F]$, so $\widetilde F_n\in\widetilde D_F^1$. Theorem~\ref{thm:empirical} gives $\sqrt n(\widetilde F_n-\widetilde F)=\mathbb F_n\rightsquigarrow J^{-1}Z$ in $A$. By Theorem~\ref{thm:inverse} and the functional delta method \citep[Theorem~3.10.4]{VW23},
\[
\mathbb Q_n\rightsquigarrow J_0^{-1}\{Z(\alpha_F)-Z\circ Q\}=J_0^{-1}(-Z\circ Q)\quad\text{in }A(0,1).
\]
Here $Z(\alpha_F)=0$ almost surely by Theorem~\ref{thm:empirical}. Applying $J_0$ proves (i). The covariance in \eqref{eq:unif-cov} follows from that theorem because $\chi_x(X)$ differs from $X\wedge x$ by a constant for finite $x$, and $\chi_\infty(X)=X$.

Weak convergence implies tightness in the separable Banach space $C_0([0,1])$, so (i) implies (ii). Conversely, (ii) implies tightness of $W_n(1)=\sqrt n(\overline X_n-\EE X)$, whence $\EE X^2<\infty$ by Lemma~\ref{lem:tight-sums}. It remains to prove continuity of $Q$. Write
\[
\omega(f,\delta)=\sup_{|u-v|\le\delta}|f(u)-f(v)|,\qquad f\in C([0,1]).
\]
Tightness and the Arzel\`a--Ascoli theorem give
\begin{equation}\label{eq:modulus}
\lim_{\delta\downarrow0}\limsup_{n\to\infty}\PP\{\omega(W_n,\delta)>\eta\}=0,\qquad\eta>0,
\end{equation}
since the modulus tends to zero uniformly on each compact subset of $C_0([0,1])$.

If $Q$ has a jump at $u_0\in(0,1)$, there are finite $a<b$ with $F(x)=u_0$ on $[a,b)$. Then $Q(u)\le a$ for $u\le u_0$, and $Q(u)\ge b$ for $u>u_0$. Set $p_n=F_n(a)$ and $T_n=\sqrt n(p_n-u_0)$. The binomial central limit theorem gives $T_n\rightsquigarrow N(0,u_0(1-u_0))$. Almost surely no observation falls in $(a,b)$. If $p_n\ge u_0$, then $Q_n\le a$ and $Q\ge b$ on $(u_0,p_n)$; if $p_n<u_0$, then $Q_n\ge b$ and $Q\le a$ on $(p_n,u_0)$. Integrating over the respective interval gives
\begin{equation}\label{eq:gap-osc}
\omega(W_n,|p_n-u_0|)\ge(b-a)|T_n|.
\end{equation}
But $|p_n-u_0|\to0$ in probability, so \eqref{eq:modulus} forces the left side of \eqref{eq:gap-osc} to converge to zero in probability: for fixed $\delta>0$, its probability of exceeding $\eta$ is at most $\PP(|p_n-u_0|>\delta)+\PP\{\omega(W_n,\delta)>\eta\}$. The nondegenerate limit of $T_n$ is a contradiction. Thus (iii) holds. The statements about $\mathbb Q_n$ follow from the isometry $J_0$.
\end{proof}

For nonnegative observations, classical uniform approximations for integrated quantiles appear in \citet[Section~10]{CsorgoCsorgoHorvath86}; related Lorenz process limits are treated in \citet[Section~23.5]{ShorackWellner86}. Theorem~\ref{thm:uniform} identifies necessary and sufficient conditions for weak convergence under the uniform norm, without requiring nonnegativity. Its necessity proof separates the sample mean obstruction from the oscillations caused by a support gap. Atoms are permitted; continuity of $Q$ excludes gaps in the support.

\section{Bootstrap consistency}\label{sec:bootstrap}

Efron's bootstrap reproduces each of the weak limits in Sections~\ref{sec:integral} and~\ref{sec:uniform} under the same hypotheses. The convergence of conditional laws is in probability for the two integral norms and almost sure for the uniform norm. A common bootstrap theorem for normalized sums supplies the linear part in each case.

\subsection{Conditional laws and a bootstrap lemma}\label{subsec:boot-lemma}

Let $M_n=(M_{n1},\dots,M_{nn})$ be independent of the data and multinomial with $n$ trials and cell probabilities $1/n$. Write
\begin{equation}\label{eq:boot-def}
\begin{gathered}
F_n^*(x)=\frac1n\sum_{i=1}^nM_{ni}\1\{X_i\le x\},\qquad Q_n^*=(F_n^*)^{-1},\\
W_n^*(u)=\sqrt n\int_0^u\{Q_n^*(v)-Q_n(v)\}\,\mathrm dv,\qquad 0\le u\le1.
\end{gathered}
\end{equation}
These processes are well defined for every sample, since both empirical quantile functions are bounded on $(0,1)$. Let $\mathcal L^*$ and $\EE^*$ denote conditional law and expectation given the data.

For a separable Banach space $B$, let $\BL_1(B)$ consist of the real functions on $B$ bounded in absolute value by one and with Lipschitz constant at most one. The bounded Lipschitz distance between Borel probability measures on $B$ is
\[
d_{\BL}(\mu,\nu)=\sup_{f\in\BL_1(B)}\left|\int_Bf\,\mathrm d\mu-\int_Bf\,\mathrm d\nu\right|.
\]
It metrizes weak convergence. For a $B$-valued bootstrap
statistic $T_n^*$ and a $B$-valued random element $V$, we call
the bootstrap consistent for the law of $V$ when
$d_{\BL}(\mathcal L^*(T_n^*),\mathcal L(V))$ tends to zero
in probability or almost surely, as specified.

These distances are ordinary random variables. To see this,
let $\tau_n$ be a $B$-valued function of the data and bootstrap
weights, and write $T_n^*=\tau_n(X_1,\dots,X_n;M_n)$.
The conditional law of $T_n^*$ is the finite mixture
$\sum_mp_n(m)\delta_{\tau_n(X_1,\dots,X_n;m)}$, where $p_n(m)$
is the multinomial probability of $m$. For any fixed law $\nu$
on $B$ and any two families $(y_m)$ and $(z_m)$ of points in $B$,
indexed by the possible values of $M_n$,
\[
\left|d_{\BL}\left(\sum_mp_n(m)\delta_{y_m},\nu\right)-d_{\BL}\left(\sum_mp_n(m)\delta_{z_m},\nu\right)\right|\le\sum_mp_n(m)\|y_m-z_m\|_B.
\]
Thus the distance is a continuous function of the finitely many statistic values, and is measurable whenever each $\tau_n(\cdot;m)$ is Borel. Conditional expectations of bounded Borel functions are measurable by the same finite-mixture representation.
In particular, $W_n^*$ is Borel in $C_0([0,1])$, and hence
in the two integral spaces: for each fixed weight vector,
the order statistics of the original sample and the resample
depend continuously on the data vector, so their integrated
quantile functions do too. No outer probabilities are needed.

We use the following bootstrap theorem for normalized sums
in a separable Banach space \citep[Remark~2.5]{GineZinn90}.

\begin{lemma}[Bootstrap of normalized sums]\label{lem:banach-bootstrap}
Let $B$ be a separable Banach space and $\theta:\RR\to B$ a Borel map with Bochner mean $\EE\theta(X)=0$ and $\EE\|\theta(X)\|_B^2<\infty$. Suppose the normalized sums $S_{n,\theta}=n^{-1/2}\sum_{i=1}^n\theta(X_i)$ converge weakly to $V$ in $B$. Then
\begin{equation}\label{eq:banach-boot}
d_{\BL}\{\mathcal L^*(S_{n,\theta}^*),\mathcal L(V)\}\longrightarrow0\quad\text{almost surely},\qquad S_{n,\theta}^*=\frac1{\sqrt n}\sum_{i=1}^n(M_{ni}-1)\theta(X_i).
\end{equation}
\end{lemma}

\begin{proof}
The assumed weak convergence and the scalar central limit
theorem imply that $V$ is centered Gaussian. Thus the
iid $B$-valued variables $\theta(X_i)$ satisfy the
central limit theorem and have a finite second norm moment.
By \citet[Remark~2.5]{GineZinn90}, the conditional laws of
their normalized bootstrap sums, centered at their sample
mean, converge weakly to $\mathcal L(V)$ almost surely.
These sums have the same conditional laws as $S_{n,\theta}^*$.
Since $d_{\BL}$ metrizes weak convergence on $B$,
\eqref{eq:banach-boot} follows.
\end{proof}

\subsection{The integral norms}\label{subsec:boot-integral}

The conditions for weak convergence of the integrated quantile process under either integral
norm also ensure bootstrap consistency. We apply
Lemma~\ref{lem:banach-bootstrap} to the linear term and use
Lemma~\ref{lem:remainder} to control the remainder.

\begin{theorem}[Bootstrap under the integral norms]\label{thm:bootstrap-integral}
Assume either
\begin{enumerate}[label=\textup{(\roman*)}]
\item $B=L^1(0,1)$ and \cond{L}, \cond{R2} hold; or
\item $B=A(0,1)$ and $\EE\{K(X)^2\}<\infty$, equivalently \cond{L}, \cond{R3} hold.
\end{enumerate}
Then
\begin{equation}\label{eq:boot-int}
d_{\BL}\{\mathcal L^*(W_n^*),\mathcal L(W)\}\longrightarrow0\quad\text{in probability},
\end{equation}
where $W$ is the limit in Theorem~\ref{thm:l1} or Theorem~\ref{thm:alexiewicz}, respectively.
\end{theorem}

\begin{proof}
In either case, Proposition~\ref{prop:conditions} and Lemma~\ref{lem:K-moment} give $\EE\{K(X)^2\}<\infty$ and \cond{W}. Apply Lemma~\ref{lem:decomposition} and \eqref{eq:finite-support} to $F_n^*$ and $F_n$, each expanded around $F$. Subtraction gives, in $L^1(0,1)$ and $A(0,1)$,
\begin{equation}\label{eq:boot-decomp}
W_n^*=S_n^*+R_n^{F_n^*}-R_n,\qquad S_n^*=\frac1{\sqrt n}\sum_{i=1}^n(M_{ni}-1)\psi_{X_i}.
\end{equation}
By Lemma~\ref{lem:remainder}, $\nLone{R_n}\to0$ in probability. Also $W_n\rightsquigarrow W$ in $B$, by
Theorem~\ref{thm:l1} in case~(i) and Theorem~\ref{thm:alexiewicz} in case~(ii). Hence $S_n=W_n-R_n\rightsquigarrow W$ in $B$. By Proposition~\ref{prop:process-decomposition}, the summands $\psi_{X_i}$ are Borel random elements of $B$ with Bochner
mean zero. Lemma~\ref{lem:linear} also gives
\[
\EE\|\psi_X\|_B^2\le\EE\bigl\{|K(X)|+\EE|K(X)|\bigr\}^2<\infty.
\]
Lemma~\ref{lem:banach-bootstrap}, applied with $\theta(x)=\psi_x$, therefore gives
$d_{\BL}\{\mathcal L^*(S_n^*),\mathcal L(W)\}\to0$ almost surely.

In case~(i) this step can also be proved directly, without \citet{GineZinn90}. Let $\Psi_i$, $M$ and $H=L^2(0,1)$ be as in the proof of Lemma~\ref{lem:linear-process}, and let $G$ be the centered Gaussian limit of $n^{-1/2}\sum_{i=1}^n\Psi_i$ in $H$. Then $S_n^*=M\Psi_n^*$ almost surely, where $\Psi_n^*=n^{-1/2}\sum_{i=1}^n(M_{ni}-1)\Psi_i$, and $W$ has the law of $MG$. Conditionally on the data, $\Psi_n^*$ is $n^{-1/2}$ times a sum of $n$ independent draws from the empirical law of $\Psi_1,\dots,\Psi_n$, centered at their average. Fix an orthonormal basis $(e_k)$ of $H$ and let $\Pi_m$ be the orthogonal projection onto the span of $e_1,\dots,e_m$. For fixed $a\in\RR^m$, put $z_i=\sum_{k\le m}a_k\langle e_k,\Psi_i\rangle$. The strong law gives, almost surely, $n^{-1}\sum_iz_i\to0$, $n^{-1}\sum_iz_i^2\to\EE z_1^2$ and $n^{-1}\sum_iz_i^2\1\{|z_i|>c\}\to\EE z_1^2\1\{|z_1|>c\}$ for every rational $c$. The Lindeberg--Feller theorem therefore gives almost sure conditional convergence of $\sum_ka_k\langle e_k,\Psi_n^*\rangle$ to $\sum_ka_k\langle e_k,G\rangle$. Taking $a$ in a countable dense subset of $\RR^m$ and using the bounded conditional second moments, $\Pi_m\Psi_n^*$ converges conditionally in law to $\Pi_mG$ for every $m$, almost surely. Moreover,
\[
\EE^*\|(I-\Pi_m)\Psi_n^*\|_H^2\le\frac1n\sum_{i=1}^n\|(I-\Pi_m)\Psi_i\|_H^2\longrightarrow\EE\|(I-\Pi_m)\Psi_1\|_H^2=\EE\|(I-\Pi_m)G\|_H^2
\]
almost surely, and the right side tends to zero as $m\to\infty$ by dominated convergence. For $f\in\BL_1(H)$, bound $|\EE^*f(\Psi_n^*)-\EE f(G)|$ by $\EE^*\|(I-\Pi_m)\Psi_n^*\|_H+|\EE^*f(\Pi_m\Psi_n^*)-\EE f(\Pi_mG)|+\EE\|(I-\Pi_m)G\|_H$. Letting $n\to\infty$ and then $m\to\infty$ gives $d_{\BL}\{\mathcal L^*(\Psi_n^*),\mathcal L(G)\}\to0$ almost surely. Since $f\circ M/\max(1,\|M\|)\in\BL_1(H)$ for $f\in\BL_1(L^1(0,1))$, the same holds for $S_n^*=M\Psi_n^*$ and $W$.

It remains to pass from the linear part $S_n^*$ to $W_n^*$.
Set $\Delta_n=\|R_n^{F_n^*}-R_n\|_B$.
Since $\|\cdot\|_B\le\|\cdot\|_1$ on $L^1(0,1)$,
Lemma~\ref{lem:remainder} gives
\[
\Delta_n\le\nLone{R_n^{F_n^*}}+\nLone{R_n}\longrightarrow0
\]
in probability under the joint law of the data and weights.
For every $f\in\BL_1(B)$, boundedness and the Lipschitz property
give $|f(W_n^*)-f(S_n^*)|\le2\wedge\Delta_n$.
Taking conditional expectations and then the supremum over $f$,
and using the law of iterated expectations, gives
\begin{equation}\label{eq:boot-lip}
d_{\BL}\{\mathcal L^*(W_n^*),\mathcal L^*(S_n^*)\}\le\EE^*(2\wedge\Delta_n),\qquad\EE\EE^*(2\wedge\Delta_n)=\EE(2\wedge\Delta_n)\longrightarrow0.
\end{equation}
The last limit follows because $2\wedge\Delta_n$ is bounded
and converges to zero in probability. We therefore have $\EE^*(2\wedge\Delta_n)\to0$ in probability by Markov's inequality, and hence \eqref{eq:boot-int} follows from the triangle inequality.
\end{proof}

The assumptions of Theorem~\ref{thm:bootstrap-integral} are precisely those required for weak convergence of the integrated quantile process under the respective integral norms. Their tail requirements differ from those needed when bootstrapping the sample mean. \citet[Theorem~1]{Athreya87}, under stable tail assumptions with index $1<\alpha<2$, obtains a random limiting conditional law for the bootstrapped mean normalized using the sample maximum. In the same tail regime, for nonnegative observations, Corollary~\ref{cor:finite-mean} and Theorem~\ref{thm:bootstrap-integral} give Gaussian convergence and bootstrap consistency for $W_n$ under both integral norms. Even on continuous functions, endpoint evaluation is not continuous under either integral norm. Thus these process conclusions do not entail bootstrap consistency for the centered sample-mean fluctuation $W_n(1)=\sqrt n(\bar X_n-\EE X)$.

The integral norm results also allow infinite means: for example, the nonnegative distribution with $\Fbar(x)=(1+x)^{-3/4}$ for $x\ge0$ has infinite mean but $\smallint_0^\infty\Fbar(x)^{3/2}\,\mathrm dx=8$, so both conclusions apply. Here $K(X)$ has a finite second moment, even though $X$ has no finite mean.

\subsection{The uniform norm}\label{subsec:boot-uniform}

The conditions for weak convergence in
Theorem~\ref{thm:uniform} also yield almost sure bootstrap
consistency. The proof uses the uniform Hadamard differentiability
established in Theorem~\ref{thm:inverse} to apply the almost sure
conditional delta method.

\begin{theorem}[Bootstrap under the uniform norm]\label{thm:bootstrap-uniform}
If $\EE X^2<\infty$ and $Q$ is continuous on $(0,1)$, then
\begin{equation}\label{eq:boot-unif}
d_{\BL}\{\mathcal L^*(W_n^*),\mathcal L(W)\}\longrightarrow0\quad\text{almost surely}
\end{equation}
in $C_0([0,1])$, where $W=-Z\circ Q$ is the limit in Theorem~\ref{thm:uniform}.
\end{theorem}

\begin{proof}
For $z\in\RR$, set $\eta_z(\cdot)=-\chi_\cdot(z)+\EE\chi_\cdot(X)\in C_e$. The map $z\mapsto\eta_z$ is Borel, $\EE\eta_X=0$ in the Bochner sense, and $\nsup{\eta_z}\le|z|+\EE|X|$. Equation~\eqref{eq:empirical-primitive} and $\sum_i(M_{ni}-1)=0$ give
\begin{align*}
J\sqrt n(\widetilde F_n-\widetilde F)&=\frac1{\sqrt n}\sum_{i=1}^n\eta_{X_i},\\
J\sqrt n(\widetilde F_n^*-\widetilde F_n)&=\frac1{\sqrt n}\sum_{i=1}^n(M_{ni}-1)\eta_{X_i}.
\end{align*}
For the second identity, integrating $F_n^*-F_n$ up to $x\in\RR$
gives $n^{-1}\sum_i(M_{ni}-1)(x-X_i)_+$.
Use $(x-X_i)_+=x_+-\chi_x(X_i)$ and $\sum_i(M_{ni}-1)=0$
to remove the $x_+$ term and insert the common centering term
$\EE\chi_x(X)$. Continuity extends the identity to $x=\pm\infty$.

By Theorem~\ref{thm:empirical},
$n^{-1/2}\sum_{i=1}^n\eta_{X_i}\rightsquigarrow Z$ in $C_e$. The strong law for integrable random elements of a separable Banach space, applied to the same summands, also gives $\nA{\widetilde F_n-\widetilde F}=\|n^{-1}\sum_i\eta_{X_i}\|_\infty\to0$ almost surely. Applying Lemma~\ref{lem:banach-bootstrap} with $\theta(z)=\eta_z$ and using the isometry $J$ then gives
\begin{equation}\label{eq:boot-input}
d_{\BL}\Bigl\{\mathcal L^*\bigl(\sqrt n(\widetilde F_n^*-\widetilde F_n)\bigr),\mathcal L(J^{-1}Z)\Bigr\}\longrightarrow0\quad\text{almost surely in }A.
\end{equation}

Almost surely, $\widetilde F_n,\widetilde F_n^*\in\widetilde D_F^1$.
Since $J_0$ is continuous and linear, Theorem~\ref{thm:inverse}
establishes the uniform Hadamard differentiability of
$J_0\circ\Upsilon$ at $\widetilde F$ tangentially to $A$.
The conditional delta method \citep[Theorem~3.10.13]{VW23},
applied using the preceding convergence results, therefore gives
\eqref{eq:boot-unif} with limit
$J_0\Upsilon'_{\widetilde F}(J^{-1}Z)
=Z(\alpha_F)-Z\circ Q=-Z\circ Q=W$.
\end{proof}

\section{The Lorenz process and the Gini coefficient}\label{sec:lorenz}

Throughout this section assume $X\ge 0$ and $0<\mu=\EE X<\infty$. Write $\bar X_n=n^{-1}\sum_{i=1}^n X_i$ and define the population and empirical Lorenz curves by
\[
L=\GL/\mu,\qquad L_n=\GL_n/\bar X_n.
\]
On $\{\bar X_n=0\}$ set $L_n(u)=u$, and use the same convention for the bootstrap curve $L_n^*$. These exceptional events have probabilities $F(0)^n$ and, conditionally, $F_n(0)^n$, respectively; both tend to zero, the latter almost surely. All curves are continuous, convex, and have endpoints zero and one.

Classical functional limit theory for empirical Lorenz curves was developed by \citet{Goldie77} and \citet[Section~11]{CsorgoCsorgoHorvath86}. Goldie's finite-variance theory, under additional continuity and tail assumptions, also uses Skorokhod's $M_1$ topology for disconnected supports, showing that the obstruction to weak convergence under the uniform norm need not prevent weak convergence under another process topology. \citet{CsorgoGastwirthZitikis98} obtain weighted Lorenz process approximations and bootstrap confidence bands under continuity of $F$ and $Q$ and a finite second moment; their Corollary 2.1 recovers the unweighted approximation.
Their bootstrap argument invokes \citet{CsorgoMason89}
and \citet[Section~17]{CsorgoCsorgoHorvath86}.

We use the integrated quantile process results above to characterize weak
convergence and tightness of the Lorenz process under the Alexiewicz, $L^1$, and uniform
norms. A finite second moment is necessary and sufficient under
either integral norm, without continuity assumptions on $F$ or $Q$;
the uniform norm additionally requires continuity of $Q$.
Bootstrap consistency holds under the corresponding conditions.
When the variance is infinite, a slower-rate limit for the centered
sample mean determines the limit of the entire Lorenz process under the
integral norms, and of the centered Gini coefficient.

The connection with the integrated quantile process is given by
the normalization identity
\begin{equation}\label{eq:normalization}
\bar X_n r_n(L_n-L)=r_n(\GL_n-\GL)-Lr_n(\bar X_n-\mu).
\end{equation}
It holds for every deterministic real $r_n$, including on
samples with zero mean, and separates the contributions of the
integrated quantile process and the sample mean.

\subsection{Exact conditions and bootstrap consistency}\label{subsec:lorenz-exact}

Put $\mathbb L_n=\sqrt n(L_n-L)$ and
$V_n=\sqrt n(\bar X_n-\mu)$.
The proof of the following result uses joint convergence of $W_n$ and $V_n$ to account for the dependence between the integrated quantile process and
the sample mean. The normalization identity then gives the
Lorenz process limit. An analogous argument using joint conditional convergence establishes bootstrap consistency.

\begin{theorem}[Exact Lorenz convergence conditions]\label{thm:lorenz}
For either $B=L^1(0,1)$ or $B=A(0,1)$, weak convergence of $\mathbb L_n$ in $B$, tightness in $B$, and tightness of $\smallint_0^1\mathbb L_n(u)\,\mathrm du$ are each equivalent to $\EE X^2<\infty$. In $C_0([0,1])$, weak convergence, or equivalently tightness, holds if and only if $\EE X^2<\infty$ and $Q$ is continuous on $(0,1)$.

Under the respective conditions the limit is the centered Gaussian random element
\begin{equation}\label{eq:lorenz-limit}
\mathbb L=\frac{W-LV}{\mu},\qquad (W,V)=(-Z\circ Q,-Z(\infty)).
\end{equation}
Here $Z$ is the Gaussian primitive in Theorem~\ref{thm:empirical}. The covariance kernel of $\mathbb L$ is $\EE\{\ell_X(u)\ell_X(v)\}$, where
\begin{equation}\label{eq:lorenz-influence}
\ell_x(u)=\frac{\psi_x(u)-L(u)(x-\mu)}{\mu},\qquad 0<u<1.
\end{equation}
In $A(0,1)$ the limit has an $L^1(0,1)$ representative; in the uniform case it has continuous paths vanishing at both endpoints.

The bootstrap process $\mathbb L_n^*=\sqrt n(L_n^*-L_n)$ satisfies, in each space under its convergence conditions,
\begin{equation}\label{eq:lorenz-boot}
d_{\BL}\{\mathcal L^*(\mathbb L_n^*),\mathcal L(\mathbb L)\}\longrightarrow 0.
\end{equation}
Convergence is in probability for the integral norms and almost surely for the uniform norm.
\end{theorem}

\begin{proof}
Suppose first that $\EE X^2<\infty$. Since $X\ge0$, we have
$Q(u)\ge0$ and $\chi_{Q(u)}(x)=x\wedge Q(u)$, so
$\psi_x(u)=\chi_{Q(u)}(x)-\EE\chi_{Q(u)}(X)$ for $0<u<1$.
Equation~\eqref{eq:empirical-primitive} therefore gives
\[
S_n=-(J\mathbb F_n)\circ Q,\qquad V_n=-(J\mathbb F_n)(\infty).
\]
The map $v\mapsto(-v\circ Q,-v(\infty))$ is continuous and linear from $C_e$ to $L^1(0,1)\times\RR$, whether or not $Q$ is continuous. Theorem~\ref{thm:empirical}, the decomposition $W_n=S_n+R_n$, and \eqref{eq:ERn} therefore yield
\begin{equation}\label{eq:joint}
(W_n,V_n)\rightsquigarrow(W,V)\quad\text{in }L^1(0,1)\times\RR.
\end{equation}
The strong law and \eqref{eq:normalization} give the limit \eqref{eq:lorenz-limit} in $L^1(0,1)$ and hence in $A(0,1)$. The jointly centered summands $(\psi_{X_i},X_i-\mu)$ identify its covariance through \eqref{eq:lorenz-influence}.

If $Q$ is continuous, Theorem~\ref{thm:uniform} and continuity of endpoint evaluation give $(W_n,V_n)\rightsquigarrow(W,W(1))$ in $C_0([0,1])\times\RR$, since $V_n=W_n(1)$. Because $\chi_{\beta_F}(X)=\chi_\infty(X)=X$ almost surely, the covariance formula in Theorem~\ref{thm:empirical} gives $\Var\{Z(\beta_F)-Z(\infty)\}=0$. Since $Z$ is centered, $W(1)=-Z(\beta_F)=-Z(\infty)=V$ almost surely, proving \eqref{eq:joint} in this space. Normalization then gives weak convergence under the uniform norm. The limit $\mathbb L=(W-LV)/\mu$ satisfies $\mathbb L(0)=0$, since $W(0)=L(0)=0$, and $\mathbb L(1)=(W(1)-V)/\mu=0$, since $L(1)=1$.

For necessity, set $a=\smallint_0^1 L(u)\,\mathrm du>0$,
where positivity follows from nonnegativity and continuity of
$L$ and $L(1)=1$. Taking $r_n=\sqrt n$ in
\eqref{eq:normalization} and integrating gives
\begin{equation}\label{eq:area-identity}
\bar X_n\int_0^1\mathbb L_n(u)\,\mathrm du=U_n(1)-aV_n.
\end{equation}
By Corollary~\ref{cor:finite-mean}, $U_n(1)$ is tight under
the standing assumptions alone. Since $\bar X_n\to\mu$
almost surely and $a>0$, \eqref{eq:area-identity} shows that
tightness of $\smallint_0^1\mathbb L_n(u)\,\mathrm du$
implies tightness of $V_n$, and hence $\EE X^2<\infty$
by Lemma~\ref{lem:tight-sums}. Since integration over $(0,1)$
is continuous under each of the three norms, this proves
necessity of the second-moment condition under each norm.

If $\mathbb L_n$ is tight in $C_0([0,1])$, the identity $W_n=\bar X_n\mathbb L_n+LV_n$ now makes $W_n$ tight there as well. Theorem~\ref{thm:uniform} forces continuity of $Q$. Together with the weak convergence established above, these necessity arguments prove all the stated equivalences.

For the bootstrap, we extend the argument of Theorem~\ref{thm:bootstrap-integral} to obtain joint convergence with the sample mean. Set $V_n^*=\sqrt n(\bar X_n^*-\bar X_n)$. Since $0\le K(x)\le\mu$ for $x\ge 0$, Lemma~\ref{lem:linear} gives $\nLone{\psi_x}\le 2\mu$. The map $x\mapsto(\psi_x,x-\mu)$ is Borel, has Bochner mean zero, and has finite second norm moment in $L^1(0,1)\times\RR$. The normalized sums of these random elements are $(S_n,V_n)$, which converge weakly to $(W,V)$ by the argument establishing \eqref{eq:joint}. Lemma~\ref{lem:banach-bootstrap} consequently gives almost sure conditional convergence of their bootstrap sums. Applying the Lipschitz argument used to obtain \eqref{eq:boot-lip}, with the second coordinate unchanged, gives
\begin{equation}\label{eq:joint-boot}
d_{\BL}\{\mathcal L^*(W_n^*,V_n^*),\mathcal L(W,V)\}\longrightarrow 0\quad\text{in probability}
\end{equation}
in $L^1(0,1)\times\RR$, and hence in $A(0,1)\times\RR$. Under quantile continuity, Theorem~\ref{thm:bootstrap-uniform} and $V_n^*=W_n^*(1)$ show that convergence also holds almost surely in $C_0([0,1])\times\RR$.

Almost surely, $Q_n\to Q$ almost everywhere on $(0,1)$ by the
Glivenko--Cantelli theorem, and
$\smallint_0^1 Q_n=\bar X_n\to\mu=\smallint_0^1 Q$ by the strong law.
Nonnegativity and Scheff\'e's lemma therefore give
$\nLone{Q_n-Q}\to0$. Since
$\nsup{\GL_n-\GL}\le\nLone{Q_n-Q}$, we obtain
$(\GL_n,\bar X_n)\to(\GL,\mu)$ almost surely in each product space.
For any of the three spaces $B$, the map
$\Phi:B\times(0,\infty)\to B$, $\Phi(g,m)=g/m$, is continuously
Fr\'echet differentiable, hence uniformly Hadamard differentiable, with
\[
\Phi'_{(\GL,\mu)}(h,v)=\frac{h-Lv}{\mu}.
\]
The conditional delta method requires both statistics to take values in the domain $B\times(0,\infty)$ of $\Phi$, which fails on $\{\bar X_n=0\}$ and $\{\bar X_n^*=0\}$. Changing a statistic on an event changes bounded Lipschitz distances between its law, or conditional law, and a fixed law by at most twice the probability, or conditional probability, of that event. These events have probability $F(0)^n\to0$ and conditional probability $F_n(0)^n$, which tends to zero almost surely because $F_n(0)\to F(0)<1$. We may therefore redefine both statistics on these events to take values in $B\times(0,\infty)$ without affecting \eqref{eq:joint}, \eqref{eq:joint-boot} or \eqref{eq:lorenz-boot}.
The conditional delta method \citep[Theorems~3.10.11 and~3.10.13]{VW23},
applied to \eqref{eq:joint} and \eqref{eq:joint-boot}, therefore gives
\eqref{eq:lorenz-boot}, in probability for the integral norms and almost
surely for the uniform norm, since
$\Phi'_{(\GL,\mu)}(W,V)=\mathbb L$.
\end{proof}

\subsection{Slower rates under infinite variance}\label{subsec:slow}

When $\EE X^2=\infty$, Theorem~\ref{thm:lorenz} rules out
root-$n$ tightness of the Lorenz process under all three norms.
Nevertheless, Corollary~\ref{cor:finite-mean} shows that the
integrated quantile process retains root-$n$ tightness under
both integral norms. At any rate $r_n=o(\sqrt n)$, the
normalization identity \eqref{eq:normalization} then shows
that a limit for the centered sample mean determines the
Lorenz process limit under both integral norms.

\begin{proposition}[Slower-rate Lorenz limit]\label{prop:slow}
Let $(r_n)$ be a deterministic sequence of positive numbers with $r_n/\sqrt n\to 0$, and suppose
\begin{equation}\label{eq:slow-mean}
r_n(\bar X_n-\mu)\rightsquigarrow S,
\end{equation}
for some random variable $S$. Then
\begin{equation}\label{eq:slow-limit}
\bigl(r_n(L_n-L),r_n(\bar X_n-\mu)\bigr)\rightsquigarrow\bigl(-(S/\mu)L,S\bigr)\quad\text{in }L^1(0,1)\times\RR,
\end{equation}
and consequently in $A(0,1)\times\RR$. If $S$ is not almost surely zero, the processes $r_n(L_n-L)$ are not tight in $C_0([0,1])$.
\end{proposition}

\begin{proof}
Corollary~\ref{cor:finite-mean} gives $\nLone{W_n}=O_P(1)$, whence
\[
\nLone{r_n(\GL_n-\GL)}=\frac{r_n}{\sqrt n}\nLone{W_n}\longrightarrow 0\quad\text{in probability.}
\]
Now \eqref{eq:normalization}, \eqref{eq:slow-mean}, and $\bar X_n\to\mu$ give the asserted weak convergence in $L^1(0,1)\times\RR$, hence also in $A(0,1)\times\RR$.

If the processes $r_n(L_n-L)$ were tight in $C_0([0,1])$, a subsequence would converge weakly to a continuous random function $Y$ with $Y(1)=0$. By the continuous embedding of $C_0([0,1])$ into $L^1(0,1)$ and the convergence already established, $Y$ would have the same $L^1(0,1)$ law as $-(S/\mu)L$, supported on the one-dimensional span of $L$. A continuous function equal almost everywhere to a multiple of $L$ equals that multiple everywhere. Since $L(1)=1$, the multiple must be zero, contradicting $\PP(S\ne 0)>0$.
\end{proof}

If $\PP(S\ne0)>0$ in Proposition~\ref{prop:slow}, then necessarily $\EE X^2=\infty$ and $r_n\to\infty$. Indeed, finite variance gives $r_n(\bar X_n-\mu)=(r_n/\sqrt n)V_n\to 0$ in probability, forcing $S=0$ almost surely. If $(r_n)$ has a bounded subsequence, the strong law gives $r_n(\bar X_n-\mu)\to 0$ almost surely along that subsequence, again forcing $S=0$ almost surely.

Infinite variance alone specifies neither the rate nor the limit in \eqref{eq:slow-mean}. For a concrete example, let $\PP(X>x)=x^{-\alpha}$ for $x\ge 1$, where $1<\alpha<2$. Then
\[
\mu=\frac{\alpha}{\alpha-1},\qquad L(u)=1-(1-u)^{(\alpha-1)/\alpha}.
\]
Taking $r_n=n^{1-1/\alpha}$, the generalized central limit theorem
\citep[Section~XVII.5, Theorem~3, p.~580]{Feller71}
gives \eqref{eq:slow-mean} with a nondegenerate
$\alpha$-stable limit $S_\alpha$ having characteristic exponent
\begin{equation}\label{eq:stable-cf}
\log\EE e^{itS_\alpha}=\alpha\int_0^\infty(e^{itx}-1-itx)x^{-\alpha-1}\,\mathrm dx.
\end{equation}
Proposition~\ref{prop:slow} therefore gives the Lorenz limit
$-(S_\alpha/\mu)L$ under both integral norms, and the processes
$r_n(L_n-L)$ are not tight in $C_0([0,1])$.

\subsection{The Gini coefficient}\label{subsec:gini}

Define the population and empirical Gini coefficients by
\[
g=1-2\int_0^1 L(u)\,\mathrm du,\qquad g_n=1-2\int_0^1L_n(u)\,\mathrm du,
\]
and define $g_n^*$ from $L_n^*$ in the same way. The area functional is continuous under both integral norms, so the following conclusions do not require quantile continuity.

\begin{corollary}[Gini limits]\label{cor:gini}
The sequence $\sqrt n(g_n-g)$ is tight if and only if $\EE X^2<\infty$. Under this condition,
\begin{equation}\label{eq:gini-limit}
\sqrt n(g_n-g)\rightsquigarrow N(0,\EE\gamma(X)^2),\qquad \gamma(x)=\frac{(1-g)(x+\mu)-2K(x)}{\mu}.
\end{equation}
The conditional law of $\sqrt n(g_n^*-g_n)$ converges to this normal law in probability. Under the assumptions of Proposition~\ref{prop:slow},
\begin{equation}\label{eq:gini-slow}
r_n(g_n-g)\rightsquigarrow\frac{1-g}{\mu}S.
\end{equation}
\end{corollary}

\begin{proof}
Since $\sqrt n(g_n-g)=-2\smallint_0^1\mathbb L_n$, tightness of
$\sqrt n(g_n-g)$ is equivalent to tightness of the signed area of
$\mathbb L_n$. By Theorem~\ref{thm:lorenz}, this is equivalent to
$\EE X^2<\infty$. The Gaussian limit and bootstrap conclusion then follow
by continuity of the area functional. To identify the variance, the
Tonelli calculation in the proof of Lemma~\ref{lem:linear} and
\eqref{eq:domain-identity} give
\[
\EE K(X)
=\int_0^\infty\Fbar(t)\PP(X>t)\,\mathrm dt
=\int_0^\infty\Fbar(t)^2\,\mathrm dt
=2\int_0^1\GL(u)\,\mathrm du=\mu(1-g).
\]
Integrating \eqref{eq:lorenz-influence} and using \eqref{eq:psi-area}
therefore gives $-2\smallint_0^1\ell_x(u)\,\mathrm du=\gamma(x)$.

Applying the continuous functional $f\mapsto-2\smallint_0^1f$ to the first coordinate in \eqref{eq:slow-limit} gives \eqref{eq:gini-slow}, since $r_n(g_n-g)=-2\smallint_0^1r_n(L_n-L)$ and $2\smallint_0^1 L=1-g$.
\end{proof}

The normal limit in \eqref{eq:gini-limit} can be degenerate even for
nonconstant $X$. For example, if $\PP(X=1)=2/3$ and $\PP(X=4)=1/3$,
then $\mu=2$, $g=1/3$, $K(1)=1$ and $K(4)=2$.
Thus $\gamma(1)=\gamma(4)=0$, and $\sqrt n(g_n-g)\to0$ in probability.

For the Pareto law in Section~\ref{subsec:slow}, we have
$g=1/(2\alpha-1)$ and $\mu=\alpha/(\alpha-1)$. Taking
$r_n=n^{1-1/\alpha}$, \eqref{eq:gini-slow} gives
\[
n^{1-1/\alpha}(g_n-g)\rightsquigarrow
\frac{2(\alpha-1)^2}{\alpha(2\alpha-1)}S_\alpha.
\]
The empirical Gini coefficient thus has a nondegenerate
$\alpha$-stable limit at the same rate as the sample mean.

Finite-variance asymptotic normality of the empirical Gini coefficient follows from the treatment of ratios of $U$-statistics in \citet[Section~9(b)]{Hoeffding48}; \citet{ZitikisGastwirth02} use $L$-statistics to treat the wider $S$-Gini family. Corollary~\ref{cor:gini} combines the Gaussian limit with its exact tightness criterion, bootstrap consistency, and a slower-rate conclusion. Stable limits for empirical Gini coefficients were studied by \citet{FontanariTalebCirillo18}.

\section{Efficiency}\label{sec:efficiency}

The preceding Gaussian limits also give efficiency bounds for regular
estimation along bounded likelihood tilts. We apply established efficiency
theory to show that the empirical integrated quantile, Lorenz and Gini
estimators attain these bounds. For the integral norms, this includes
integrated quantile curves with an infinite right mean. We also show that,
under $\EE\{K(X)^2\}<\infty$, \cond{R2} is necessary for any regular
$L^1$ estimator of $\GL$, and that infinite variance excludes regular
estimation of the Lorenz curve and Gini coefficient for
nonnegative laws with finite positive mean.

\subsection{An efficiency criterion}\label{subsec:tilts}

Let $P$ denote the law of $X$, and write
$Pf=\smallint_{\RR}f\,\mathrm dP=\EE f(X)$.
For a probability law $R$, let $\GL_R$ denote the corresponding integrated
quantile function. Let $\mathcal H=L_0^\infty(P)$ be the space of bounded measurable functions $h$ with $Ph=0$, equipped with the norm $\|h\|_{P,2}=(Ph^2)^{1/2}$. Its closure is $L_0^2(P)$.
For each fixed $h\in\mathcal H$, consider the path of probability measures
\begin{equation}\label{eq:tilt}
\mathrm dP_t(x)=\{1+th(x)\}\,\mathrm dP(x),
\qquad |t|\nsup{h}<1.
\end{equation}
We call $h$ the score of this path. For each sufficiently large $n$,
write $P_{n,h}$ for the measure on this path corresponding to $t=n^{-1/2}$.

Let $\mathcal P$ be a model, that is, a collection of probability laws
on $\RR$ containing $P$ and, for every fixed $h\in\mathcal H$, the
measures $P_t$ for all sufficiently small $|t|$. Let $B$ be a separable
Banach space and $\theta:\mathcal P\to B$ a parameter. A sequence of Borel estimators $T_n$ is \emph{regular at $P$} if
\[
\sqrt n\{T_n-\theta(P_{n,h})\}\rightsquigarrow\Pi\quad\text{under }P_{n,h}^{\otimes n}
\]
for every $h\in\mathcal H$, with the same tight Borel limit law $\Pi$.

We call $\theta$ differentiable along these paths if
\[
\frac{\theta(P_t)-\theta(P)}{t}\longrightarrow\dot\theta(h)
\quad\text{in }B\quad(t\to0),\qquad h\in\mathcal H,
\]
for a linear map $\dot\theta:\mathcal H\to B$ that is continuous for
$\|\cdot\|_{P,2}$. For such parameters, whenever a regular estimator
exists, the convolution theorem identifies a centered Gaussian law whose
convolution with another law gives every regular limit law
\citep[Theorem~3.12.2]{VW23}. We call an estimator \emph{efficient}
if it is regular and attains that Gaussian law.

The following standard criterion requires the same function $\eta$ to
describe the estimator's first-order fluctuation and the parameter's
response to a bounded tilt; compare \citet[Corollary~5.2.1]{BKRW93}.

\begin{lemma}[Efficiency from asymptotic linearity]\label{lem:al-efficient}
Let $T_n$ be Borel estimators and $\eta:\RR\to B$ a Borel map, with Bochner mean $P\eta=0$ and $P\|\eta\|_B^2<\infty$. Suppose, under $P^{\otimes n}$,
\begin{equation}\label{eq:al}
\sqrt n\{T_n-\theta(P)\}=S_{n,\eta}+o_P(1),\qquad S_{n,\eta}=\frac{1}{\sqrt n}\sum_{i=1}^n\eta(X_i)\rightsquigarrow V\quad\text{in }B,
\end{equation}
and, for every $h\in\mathcal H$,
\begin{equation}\label{eq:derivative-tilt}
\frac{\theta(P_t)-\theta(P)}{t}\longrightarrow P[h\eta]
\quad\text{in }B\quad(t\to0).
\end{equation}
Then $T_n$ is efficient with centered Gaussian limit $V$.
\end{lemma}

\begin{proof}
Cauchy--Schwarz makes $\dot\theta(h)=P[h\eta]$ continuous in
$\|\cdot\|_{P,2}$. For each $b^*\in B^*$, the scalar parameter
$b^*\circ\theta$ has derivative $h\mapsto P[h\,b^*(\eta)]$.
Since $b^*\circ\eta\in L_0^2(P)$ and $\mathcal H$ is dense in
$L_0^2(P)$, this function is its efficient influence function.
Applying the scalar asymptotic linearity criterion in
\citet[equation~(2.10)]{V91a} to \eqref{eq:al} gives efficiency
of $b^*(T_n)$; for a proof of this criterion see \citet[Corollary~5.2.1]{BKRW93}.

Equation~\eqref{eq:al} also gives weak convergence of
$\sqrt n\{T_n-\theta(P)\}$ to $V$ in $B$, and hence tightness.
Efficiency of $T_n$ now follows from \citet[Theorem~2.2]{V91a}. The scalar central limit theorem shows that $V$ is
centered Gaussian.
\end{proof}

\subsection{The integrated quantile curve}\label{subsec:eff-curve}

For the integral norms, the earlier asymptotic expansions reduce
efficiency to differentiating the integrated quantile curve along bounded
tilts. Under the uniform norm, we transfer efficiency from the empirical
primitive through the Hadamard derivative established in
Section~\ref{subsec:differentiability}.

\begin{theorem}[Efficiency of the integrated quantile estimator]\label{thm:efficiency}
Assume one of the following:
\begin{enumerate}[label=\textup{(\roman*)}]
\item $B=A(0,1)$ and $\EE\{K(X)^2\}<\infty$;
\item $B=L^1(0,1)$ and \cond{L}, \cond{R2} hold;
\item $B=C_0([0,1])$, $\EE X^2<\infty$, and $Q$ is continuous on $(0,1)$.
\end{enumerate}
In each case, take the model of all laws satisfying the stated conditions, with $K$ and $Q$ computed under the law in question. Then $\GL_n$ is efficient for $\GL$ in $B$, with the limit $W$ of Theorem~\ref{thm:alexiewicz}, \ref{thm:l1}, or~\ref{thm:uniform}, respectively.
\end{theorem}

\begin{proof}
The models contain the bounded tilts. Indeed, fix $h\in\mathcal H$ and take $t$ with $\delta=|t|\nsup{h}<1$. The density of $P_t$ relative to $P$ lies between $1-\delta$ and $1+\delta$. Its cdf and survival function satisfy the same comparisons with $F$ and $\Fbar$, respectively. These bounds preserve \cond{L} and \cond{R2} in case (ii), and the finite second moment in case (iii); in case (i), writing $K_{t,h}$ for the tilted version of $K$, they give $|K_{t,h}(x)|\le(1+\delta)|K(x)|$ and $P_tK_{t,h}^2\le(1+\delta)^3PK^2$. The tilts also preserve quantile continuity in case (iii) because $1+th$ is strictly positive.

For the integral norms in cases (i) and (ii), the hypotheses imply \cond{W} and $\EE\{K(X)^2\}<\infty$, by Lemma~\ref{lem:K-moment} and Proposition~\ref{prop:conditions}. To apply Lemma~\ref{lem:al-efficient}, set $\eta(x)=\psi_x$.
Lemma~\ref{lem:linear} makes $\eta$ continuous, hence Borel, into
$L^1(0,1)$ and gives $\eta(X)$ Bochner mean zero. These properties
carry over to $A(0,1)$ via the continuous linear inclusion
$L^1(0,1)\to A(0,1)$. The norm bound in that lemma and
Cauchy--Schwarz give
$\EE\|\eta(X)\|_B^2\le \EE\nLone{\psi_X}^2\le 4\EE K(X)^2<\infty$. Proposition~\ref{prop:process-decomposition} and Lemmas~\ref{lem:remainder} and~\ref{lem:linear-process} give \eqref{eq:al} in the respective space.

To verify \eqref{eq:derivative-tilt}, set $H_h(x)=\EE[h(X)\1\{X\le x\}]$. The tilted cdf is $F_t=F+tH_h$. Since $Ph=0$, we also have
$H_h(x)=-\EE[h(X)\1\{X>x\}]$. These two representations give
\begin{equation}\label{eq:Hh-bound}
|H_h|\le\nsup{h}(F\wedge\Fbar),\qquad \int_{\RR}H_h(x)^2\,\mathrm dx\le\nsup{h}^2\biggl\{\EE X_-+\int_0^\infty\Fbar(x)^2\,\mathrm dx\biggr\}<\infty.
\end{equation}
For the integral bound, split at zero, use $F^2\le F$ on the negative
half-line, and apply the identity
$\smallint_{-\infty}^0F(x)\,\mathrm dx=\EE X_-$.
The bound is finite by \cond{W}.

For $0<u<1$, put $q=Q(u)$. Since $F(y)<u$ if and only if $y<q$,
Fubini gives
\[
\begin{aligned}
-\int_{\RR}H_h(y)\1\{F(y)<u\}\,\mathrm dy
&=-\EE\biggl[h(X)\int_{-\infty}^q\1\{X\le y\}\,\mathrm dy\biggr]\\
&=-\EE[h(X)(q-X)_+]=\EE[h(X)\psi_X(u)].
\end{aligned}
\]
The last equality uses $Ph=0$ and $(q-X)_+=q-X\wedge q$.
The interchange is justified by
$\EE[|h(X)|(q-X)_+]\le\nsup{h}(q_++\EE X_-)<\infty$.
The preceding norm bound also makes $h(X)\psi_X$ Bochner integrable
in $L^1$, so the linear term in \eqref{eq:decomp} is $t\EE[h(X)\psi_X]$.
From \eqref{eq:area} we therefore obtain
\begin{equation}\label{eq:tilt-identity}
\nLone{\GL_{P_t}-\GL-t\EE[h(X)\psi_X]}=\frac{t^2}{2}\int_{\RR}H_h(x)^2\,\mathrm dx.
\end{equation}
Dividing by $|t|$ gives the path derivative $\EE[h(X)\psi_X]$ in
$L^1(0,1)$ and in $A(0,1)$ as $t\to0$.
Thus \eqref{eq:derivative-tilt} holds, and
Lemma~\ref{lem:al-efficient} proves efficiency under both integral norms.

For the uniform norm in case (iii), consider the empirical primitive $J\widetilde F_n$ in
$C_e$. Along a bounded tilt,
\[
J(\widetilde F_t-\widetilde F)=t\Lambda_h,
\qquad \Lambda_h(x)=-\EE[h(X)\chi_x(X)].
\]
Since $|\chi_x(X)|\le|X|$, this derivative is continuous with respect to $\|\cdot\|_{P,2}$. Each coordinate of $J\widetilde F_n=-n^{-1}\sum_i\chi_\cdot(X_i)$
is an efficient empirical mean. The point evaluations $e_x(v)=v(x)$ have operator norm at most one
and satisfy $\nsup{v}=\sup_{x\in\ER}|e_x(v)|$ for $v\in C_e$.
Theorem~\ref{thm:empirical} gives tightness of
$J\mathbb F_n=\sqrt n\{J\widetilde F_n-J\widetilde F\}$ in $C_e$.
Thus \citet[Theorem~2.2]{V91a}, applied to the family of point evaluations,
gives efficiency of $J\widetilde F_n$.
Theorem~\ref{thm:inverse} makes the map
$J\widetilde G\mapsto\GL_G$ Hadamard differentiable at
$J\widetilde F$ on $J\widetilde D_F^1$, which contains the tilted
and, almost surely, empirical primitives. Efficiency of $\GL_n$
therefore follows from \citet[Theorem~3.1]{V91a}.
That theorem requires $J\widetilde F_R\in J\widetilde D_F^1$ for every law $R$ of the model, which fails for laws in the model of case~(iii) that assign positive probability to the complement of $[\alpha_F,\beta_F]$. We therefore apply it to the submodel consisting of $P$ and its bounded tilts. Each tilt has the same null sets as $P$, so it lies in this submodel's domain. Regularity, differentiability along tilts and the convolution bound involve the model only through these paths, so efficiency in the submodel is efficiency in the model of case~(iii).
The paths in \citet{V91a} are one-sided, with $t\downarrow0$. The two-sided derivative of Section~\ref{subsec:tilts} follows, because the tilt with score $h$ at time $-t$ is the tilt with score $-h$ at time $t$, and the derivative is linear in $h$.
\end{proof}

The convolution theorem also gives an exact condition for regular
$L^1$ estimation in the model of case~\textup{(i)}, consisting of all
laws satisfying $\EE\{K(X)^2\}<\infty$. At any law in this model,
a regular estimator of $\GL$ in $L^1(0,1)$ exists if and only if
\cond{R2} holds.

Sufficiency follows from Theorem~\ref{thm:efficiency}. For necessity,
\eqref{eq:tilt-identity} gives the path derivative in $L^1(0,1)$ even
without \cond{R2}, and this derivative is continuous with respect to
$\|\cdot\|_{P,2}$ because $\EE\nLone{\psi_X}^2\le4\EE K(X)^2<\infty$.
If a regular estimator existed, the convolution theorem would give its
limit law a centered Gaussian factor $G$ in $L^1(0,1)$ with
$\Var\{b^*(G)\}=\EE\{b^*(\psi_X)^2\}$ for every continuous linear
functional $b^*$ on $L^1(0,1)$.
The integrals of $G$ over the dyadic blocks $[1-2^{-k},1-2^{-k-1})$
have the variance lower bounds established in the proof of
Theorem~\ref{thm:l1}. If \cond{R2} fails, their standard deviations
are not summable, and the Paley--Zygmund argument of that proof
contradicts $\nLone{G}<\infty$.
Thus, when \cond{R2} fails, $\GL_n$ remains efficient in $A(0,1)$,
while no regular estimator of $\GL$ in $L^1(0,1)$ exists.

\subsection{Lorenz curves and the Gini coefficient}\label{subsec:eff-lorenz}

Joint efficiency of the empirical integrated quantile curve and the
sample mean gives efficiency of their ratio, the empirical Lorenz curve;
integration then gives efficiency of the empirical Gini coefficient.

\begin{corollary}[Lorenz and Gini efficiency]\label{cor:lorenz-efficiency}
Take the model of all nonnegative laws with finite positive mean,
and fix a law $P$ in this model satisfying $\EE X^2<\infty$. Then $L_n$ is efficient for $L$ in $L^1(0,1)$
and $A(0,1)$, and $g_n$ is efficient for $g$. If also $Q$ is
continuous on $(0,1)$, then $L_n$ is efficient in $C_0([0,1])$.
\end{corollary}

\begin{proof}
The sample mean $\overline X_n$ is efficient because $\EE X^2<\infty$, and $\GL_n$ is efficient in $B$ by
Theorem~\ref{thm:efficiency}, where $B$ is $A(0,1)$, $L^1(0,1)$ or, under quantile continuity, $C_0([0,1])$. Thus \citet[Theorem~4.1]{V91a} gives
joint efficiency of $(\GL_n,\overline X_n)$ in $B\times\RR$. Since $\overline X_n\to\mu>0$, \citet[Theorem~3.1]{V91a} applies
to the smooth map $(f,m)\mapsto f/m$ on $B\times(0,\infty)$, proving Lorenz efficiency in $B$.
Under $P_{n,h}^{\otimes n}$, the event $\{\overline X_n=0\}$, where the estimator leaves this domain, has probability $P_{n,h}(\{0\})^n\to0$, because $P_{n,h}(\{0\})\to F(0)<1$; changing an estimator on events whose probability vanishes under every $P_{n,h}^{\otimes n}$ affects neither regularity nor efficiency. As in the proof of Theorem~\ref{thm:efficiency}, the one-sided path derivatives of \citet{V91a} extend to two-sided ones by replacing $h$ with $-h$.
Applying the continuous affine map
$f\mapsto1-2\smallint_0^1 f$ proves Gini efficiency.
\end{proof}

Finite variance is also necessary for regular estimation in this model.
If $\EE X^2=\infty$, no regular estimator of $g$ exists,
and no regular estimator of $L$ exists in any of the three spaces.

To show this, first note that along a bounded tilt the mean satisfies
$\mu_t=\mu+t\EE[h(X)(X-\mu)]$.
By \eqref{eq:tilt-identity} and \eqref{eq:psi-area}, which do not require $\EE X^2<\infty$, the derivative
at $t=0$ of $\smallint_0^1\GL_{P_t}(u)\,\mathrm du$ is
$\EE[h(X)\{K(X)-\EE K(X)\}]$. The quotient rule applied to
$g(P_t)=1-2\mu_t^{-1}\smallint_0^1\GL_{P_t}(u)\,\mathrm du$
then gives
\[
\begin{aligned}
\left.\frac{\mathrm d}{\mathrm dt}g(P_t)\right|_{t=0}
&=-\frac{2}{\mu}\EE[h(X)\{K(X)-\EE K(X)\}]+\frac{1-g}{\mu}\EE[h(X)(X-\mu)]\\
&=\EE[h(X)\gamma(X)]=P[h\gamma],
\end{aligned}
\]
where we use $2\smallint_0^1\GL(u)\,\mathrm du=\EE K(X)=\mu(1-g)$.
This derivative is valid under the finite-mean assumption alone.

When $\EE X^2=\infty$, the formula for $\gamma$ in \eqref{eq:gini-limit}, together with $0\le K(X)\le\mu$ and $1-g>0$, implies $P\gamma=0$, $P|\gamma|<\infty$, and $P\gamma^2=\infty$. Suppose a regular estimator of $g$ had limit law $\Pi$. Fix $h\in\mathcal H$ with $Ph^2>0$. On the one-dimensional score space $\{sh:s\in\RR\}$, the derivative $sh\mapsto sP[h\gamma]$ is continuous with respect to $\|\cdot\|_{P,2}$, since
\[
|sP[h\gamma]|=\frac{|P[h\gamma]|}{\sqrt{Ph^2}}\|sh\|_{P,2},
\]
and the coefficient is finite because $h$ is bounded and $P|\gamma|<\infty$. The estimator is regular along all tilts with scores $sh$, $s\in\RR$.
Applying the scalar convolution theorem to this one-dimensional family therefore gives $\Pi$ a Gaussian
convolution factor of variance $\sigma_h^2\coloneqq(P[h\gamma])^2/Ph^2$. That is, $\Pi=N(0,\sigma_h^2)\ast\nu_h$ for some probability law $\nu_h$.

Take $h_M=\gamma\1\{|\gamma|\le M\}-P[\gamma\1\{|\gamma|\le M\}]$.
Since $P\gamma=0$, we have
$P[h_M\gamma]=P[\gamma^2\1\{|\gamma|\le M\}]$;
also, centering decreases the second moment, so
$Ph_M^2\le P[\gamma^2\1\{|\gamma|\le M\}]$.
Thus, for all sufficiently large $M$, $Ph_M^2>0$ and
\[
\sigma_{h_M}^2=\frac{(P[h_M\gamma])^2}{Ph_M^2}\ge P[\gamma^2\1\{|\gamma|\le M\}]\longrightarrow\infty.
\]
Taking characteristic functions in the convolution identity gives
\[
|\widehat\Pi(s)|=\exp(-s^2\sigma_{h_M}^2/2)|\widehat\nu_{h_M}(s)|
\le\exp(-s^2\sigma_{h_M}^2/2),
\]
since the characteristic function of the probability law $\nu_{h_M}$ has modulus at most one.
As $M\to\infty$, this forces $\widehat\Pi(s)=0$ for every $s\ne0$, contradicting continuity at zero. This excludes a regular Gini estimator. Composing a regular Lorenz estimator with $f\mapsto 1-2\smallint_0^1 f$ would give a regular Gini estimator, so regular Lorenz estimation is also excluded under all three norms.

The nonexistence of regular Lorenz and Gini estimators under $\EE X^2=\infty$ illustrates the connection between regular
estimability and differentiability established by
\citet[Theorem~2.1]{V91b}. Under the finite-mean assumption, the derivative of $t\mapsto g(P_t)$
at zero exists and equals $P[h\gamma]$ for every bounded score
$h\in\mathcal H$. When $\EE X^2=\infty$, the truncation argument above
shows that the resulting linear map $h\mapsto P[h\gamma]$ is not
continuous for $\|\cdot\|_{P,2}$, although its restriction to each one-dimensional
score space is continuous. Thus the existence of individual path
derivatives does not supply the continuous derivative required for
regular estimation.

\section*{Acknowledgments}

The authors used ChatGPT Astra (OpenAI) and Claude Fable (Anthropic) to assist with mathematical development, formalization of proofs, literature searches, and drafting and revision of the manuscript. The authors take responsibility for the mathematical arguments, bibliographic references, and final text.

\begingroup
\raggedbottom
\urlstyle{same}

\endgroup

\end{document}